\documentclass[11pt,reqno,oneside]{amsart}
\usepackage[a4paper,textwidth=160mm,textheight=240mm,centering,headsep=6mm]{geometry}
\usepackage{amsmath,amssymb,booktabs,tikz}
\usetikzlibrary{calc}
\usepackage{array}
\usepackage[expansion=false]{microtype}
\usepackage[hidelinks]{hyperref}
\hypersetup{pdftitle={The honeycomb inequality for regular polygonal norms}}
\newtheorem{theorem}{Theorem}[section]
\newtheorem{lemma}[theorem]{Lemma}
\newtheorem{proposition}[theorem]{Proposition}
\newtheorem{corollary}[theorem]{Corollary}
\newtheorem{question}{Question}
\newcommand{\RR}{\mathbb R}
\newcommand{\ZZ}{\mathbb Z}
\newcommand{\area}[1]{\lvert #1\rvert}
\newcommand{\per}{\operatorname{per}}

\newcommand{\inte}{\operatorname{int}}
\newcommand{\conv}{\operatorname{conv}}
\newcommand{\relint}{\operatorname{relint}}
\newcommand{\avp}{\underline P_1}
\newcommand{\cT}{\mathcal T}
\numberwithin{equation}{section}
\title[Honeycombs for regular polygonal norms]{The honeycomb inequality for regular polygonal norms}
\author[S. Wang]{Shanshan Wang}
\address{Bolyai Institute, University of Szeged, Aradi v\'ertan\'uk tere 1,
H-6720 Szeged, Hungary, and Department of Basic Sciences, GAMF Faculty
of Engineering and Computer Science, John von Neumann University,
Izs\'aki \'ut 10, 6000 Kecskem\'et, Hungary}
\email{shanshanwang@server.math.u-szeged.hu}
\thanks{Partially supported by the Hungarian Science Foundation (NKFIH) grants 147544, and 2024-1.2.8-TÉT-IPARI-CN-2025-00011, and by the University Research Scholarship Programme (EKÖP) no. EKÖP-26-3-SZTE-475.}
\date{}
\date{}
\begin{document}
\begin{abstract}
We prove the sharp mean-perimeter honeycomb inequality for normal
convex unit-area tilings in the regular octagonal, decagonal and
tetradecagonal norms. These are exactly the regular polygonal cases
not covered by the weak \(1/2\)-Dowker criterion. Together with the
earlier theorem of L\'angi and Wang, this settles the ordinary
mean-perimeter problem for every norm with a regular polygonal unit
ball. The key is to use the geometry of shared sides to pay for
low-sided tiles whose perimeters fall below the side-count bound.
The decagonal proof uses a planar matching; the tetradecagonal
proof uses a separate matching and local rerouting. No periodicity,
edge-to-edge incidence or restriction on side directions is assumed.
The conclusion also holds in explicit neighborhoods of the octagonal
and decagonal isoperimetrices and for a family of nonregular
isoperimetrices.
\end{abstract}

\maketitle

\section{Introduction and main results}\label{sec:start}
L.~Fejes T\'oth proved the Euclidean honeycomb theorem for convex
tilings \cite{FT}, and Hales established it for general equal-area
partitions \cite{Hales}. L\'angi and Wang \cite[Question~1.1]{LW}
ask whether translates of a centrally symmetric hexagon minimize
the mean perimeter of a normal convex unit-area tiling in every
normed plane. The perimeter in this question is the ordinary
first power of the normed perimeter.

Fix a Euclidean structure and its area measure on \(\RR^2\), and
write \(D\) for the Euclidean unit disk. Let \(M=-M\) be the unit
ball of the norm and \(W=-W\) its isoperimetrix, obtained by
rotating the polar of \(M\) through \(\pi/2\). For a convex body
\(K\), let \(h_K(u)=\max_{x\in K}\langle x,u\rangle\).
Write \(V(F,K)\) for mixed area, normalized by
\(\area{F+tK}=\area F+2tV(F,K)+t^2\area K\). For a polygon \(F\)
with sides \(e\) of Euclidean length \(|e|\) and outer unit normal
\(u_e\), the support-function formula gives
\begin{equation}\label{eq:mixedper}
 \mathcal P_K(F):=2V(F,K)=\sum_e |e|h_K(u_e),\qquad
 P_M(F)=\mathcal P_W(F),\qquad \per(F)=\mathcal P_D(F).
\end{equation}
Here \(P_M\) denotes normed perimeter and \(\per\) Euclidean
perimeter. Minkowski's first inequality gives
\(\mathcal P_K(F)\ge2\sqrt{\area F\area K}\), with equality for
full-dimensional convex bodies exactly when they are homothetic.

Let \(A_k=A_k(W)\) be the least area of a polygon with at most \(k\)
sides containing \(W\), and put \(u_k=2\sqrt{A_k}\).
For a unit-area convex \(k\)-gon \(F\) let \(F^*\) be the intersection
of the supporting half-planes of \(W\) with the outer normals of \(F\).
Then \(\mathcal P_W(F)=\mathcal P_{F^*}(F)\) and
\begin{equation}\label{eq:cell}
                     P_M(F)\ge 2\sqrt{\area{F^*}}\ge u_k .
\end{equation}
This is Chakerian's polygonal isoperimetric inequality
\cite{Chakerian,LW}. Dowker's theorem gives the discrete convexity
of \(A_k\) and a centrally symmetric minimizer at \(k=6\)
\cite{Dowker,LW}. Its genuine sides support \(W\), so
\eqref{eq:mixedper} gives perimeter twice its area. After rescaling,
its translates tile with the least perimeter of a unit-area
centrally symmetric hexagonal tile,
\begin{equation}\label{eq:hex}
                         h(W)=2\sqrt{A_6(W)} .
\end{equation}
Parallelograms are included as degenerate centrally symmetric hexagons.

We consider tilings of the plane by compact convex sets of area one
with pairwise disjoint interiors. A tiling is \emph{normal}
if all cells contain
a Euclidean disk of a common positive radius and have a common finite
diameter bound. We assume normality and unit area throughout.
Write \(\cT(R)=\{C\in\cT:C\subset RD\}\) and
\(N_R=\#\cT(R)\). For isoperimetrix \(W\), write \(P_W(C)=P_M(C)\).
We use the following disk-window formulation of the first-moment
question of \cite[Question~1.1]{LW}. It implies the published
formulation when the average exists.
\begin{question}[Normed honeycomb]\label{ques:first-moment}
For every \(W\) and every normal convex unit-area tiling, is
\[
 \avp(\cT):=\liminf_{R\to\infty}
      \frac1{N_R}\sum_{C\in\cT(R)}P_W(C)\ \ge\ h(W)?
\]
\end{question}

\begin{theorem}[Regular polygonal norms]\label{thm:allregular}
The sharp bound in Question~\ref{ques:first-moment} holds for
every normed plane with a regular polygonal isoperimetrix.
It also holds if some invertible linear image of the isoperimetrix
lies between \((1-\varepsilon)V_m\) and \((1+\varepsilon)V_m\),
for \((m,\varepsilon)=(8,10^{-8})\) or \((10,10^{-6})\), where
\(V_m\) denotes the regular \(m\)-gon of unit inradius.
\end{theorem}
The regular-polygon cases other than \(8,10,14\) were proved in
\cite[Theorem~3.1]{LW}. We treat these three, respectively, in
Theorems~\ref{thm:main}, \ref{thm:decagon-full}, and
\ref{thm:tetradec-full}. The norm unit ball and the isoperimetrix
are regular simultaneously; the two are related by polarity
and a quarter-turn. The bound is affine covariant: applying
an invertible \(L\) to both \(W\) and the tiles multiplies
mixed area by \(|\det L|\). After rescaling the tiles to unit area,
their normalized perimeters and the benchmark both scale by
\(\sqrt{|\det L|}\). The disk-window result is unchanged by
using the corresponding fixed ellipse (the boundary estimates
hold for either window).

L\'angi and Wang proved the mean-squared-perimeter inequality for
every norm. For ordinary mean perimeter, their argument applies whenever \(k\mapsto u_k\) admits an
affine minorant equal to \(u_6\) at six, the weak \(1/2\)-Dowker
condition \cite[Definition~1.4 and Theorems~1.1, 1.3]{LW}.
Indeed, the average graph-edge count is at most six asymptotically.
The condition fails for the regular octagon, decagon and
tetradecagon \cite[Theorem~3.2]{LW}.

For example, the formal four--eight and five--seven averages
for the regular octagon of inradius one are
\[
 (u_4+u_8)/2< (u_5+u_7)/2<h
 \quad (3.82035944,\ 3.82352752,\ 3.82458063\text{, respectively}).
\]
These configurations cannot be ruled out by the individual
polygonal bounds alone. L\'angi and Wang \cite[after Theorem~3.2]{LW}
observed that optimal polygons of different types need not fit
together. Our approach quantifies that obstruction by comparing
the length of a shared segment in its two incident polygons.

The common strategy is to compare each perimeter with a decreasing
affine function of graph-edge count, equal to \(h(W)\) at six.
The Euler surplus pays for deficits at vertices of degree at least
four. Only entirely trivalent quadrilaterals and pentagons remain
in the octagonal case, and only pentagons in the other two cases.
We exploit the following incompatibility: a side that is long in
a nearly optimal pentagon need not be long in a nearly optimal
neighbor. Displacing a supporting line quantifies the resulting
reserve; a small exterior turn at a third tile can supply a reserve
instead. Local geometry and simultaneous accounting then give the
sharp bound.

The octagonal proof includes a density and periodic rigidity
statement. For the decagon and tetradecagon, convex allocation
of normal gaps provides the angular estimates, and matching
assigns charges to neighbors; the tetradecagon additionally requires
one-step rerouting. The remaining sections give an all-norm lower
bound, a result for two cells per translation period, a general
defect-count inequality, and exact nonregular examples. Related
stability estimates concern individual Euclidean polygons or
partitions \cite{IN,CM}; anisotropic lattice fundamental domains
\cite{CN} impose a single translation orbit.

\subsection*{Tiling vertices and Euler's formula}
A compact set meets finitely many cells. Indeed all cells meeting
it are contained in its closed neighborhood of radius the common
diameter bound \(D_0\), and have disjoint unit-area interiors. Applied
to the \(D_0\)-neighborhood of any cell, the same argument gives a
uniform bound on its number of neighbors, including point contacts.
Every boundary point belongs to a neighbor, by local finiteness
and the covering property. Each pair of distinct convex cells is
separated by a line, so its common part is empty, a point or a
segment. Consequently a cell boundary is covered by finitely many
segments and points, and the cell is a polygon.

A \emph{genuine side} is a maximal straight segment of a cell boundary.
The \emph{tiling vertices} are the genuine corners of all cells.
The consecutive tiling vertices on the boundary of \(C\) define its
\(k(C)\) \emph{graph edges}. For the role of vertices interior to
sides in hexagon tilings, see Frettl\"oh, Glazyrin and L\'angi
\cite{FGL}. A point in the relative interior of a
positive-length contact lies in the relative interiors of sides of
both cells. In a sufficiently small disk the cells occupy the two
closed half-disks. Thus no third cell has a vertex there, and a
positive-length contact is exactly one graph edge, since at each
endpoint at least one of the two contacting sides ends. This gives
uniform bounds on \(k(C)\) and on the full vertex degrees \(d(v)\).
Every vertex has \(d(v)\ge3\), since two sectors that fill a disk
with angles at most \(\pi\) would both be flat. Monotonicity of
\(A_k\) extends \eqref{eq:cell} to the graph-edge count \(k(C)\).

\begin{lemma}\label{lem:euler}
Let \(\Omega\) be the unit disk or any fixed nondegenerate ellipse
centered at the origin. Let \(\mathcal F_R\) be the cells contained
in \(R\Omega\), let \(\mathcal V_R\) be their tiling vertices, and
set \(N=\#\mathcal F_R\), \(X=\sum_{v\in\mathcal V_R}(d(v)-3)\).
Then
\begin{equation}\label{eq:euler}
 N=|\Omega|R^2+O(R),\qquad
 6N-\sum_{C\in\mathcal F_R}k(C)=2X+O(R).
\end{equation}
The number of graph edges from these cells to exterior cells is
\(O(R)\). Constants may depend on the tiling and on \(\Omega\).
\end{lemma}
\begin{proof}
Cells meeting the boundary of \(R\Omega\), and their neighbors,
lie in a strip of fixed width around a curve of length \(O(R)\).
The strip has area \(O(R)\), so it meets \(O(R)\) cells, vertices
and graph edges by the preceding bounds. This gives the area count.
For the second identity clip the tiling to \(R\Omega\) and include
its boundary arcs as edges. Let \(V,E,F\) count the vertices, edges
and two-dimensional faces of this subdivision of a disk, and let
\(E_\partial\) count its boundary arcs. With clipped degrees \(d'\)
and face counts \(k'\), Euler's formula and the two incidence
identities give
\begin{gather*}
 V-E+F=1,\qquad \sum d'=2E,\qquad \sum k'=2E-E_\partial,\\
 6F-\sum k'=6+2\sum(d'-3)+E_\partial .
\end{gather*}
Changing to whole faces and full degrees affects only the boundary
strip. The same estimate covers radii through a vertex or tangent
to a side, by moving to a generic radius within distance one.
\end{proof}
In disk patches we suppress the dependence of the \(O(R)\) terms
on the fixed tiling. In particular \(\sum k(C)\le6N_R+O(R)\).

\subsection*{A two-cell inequality for arbitrary side directions}
Let \(K\subset W\) be a convex body. For a polygon \(F\), form
\(Q_F(0)\) from the support half-planes of \(K\) in the genuine
side normals of \(F\). Choose a side normal \(u\). Write \(Q_F(x)\)
for the intersection obtained by replacing its support value
\(h_K(u)\) by \(h_K(u)+x\). The parameter \(x\) is signed.

\begin{lemma}\label{lem:twofaces}
Suppose two unit-area cells \(C,C'\) meet in a segment that is
a whole genuine side of both. Choose this side in each auxiliary
construction and suppose that all prescribed normals give genuine
sides at zero. Let \(r,s>0\). For every \(z\) for which the two auxiliary
polygons retain their genuine side lists from displacement zero to
\(rz,-sz\), respectively,
\begin{equation}\label{eq:pair}
 \frac{P_M(C)}r+\frac{P_M(C')}s\ \ge\
 \frac{2\sqrt{|Q_C(rz)|}}r+\frac{2\sqrt{|Q_{C'}(-sz)|}}s .
\end{equation}
If \(\theta_-,\theta_+\) are the exterior turns at the ends of the
distinguished side and \(l_F\) its length in \(Q_F(0)\), then
\begin{equation}\label{eq:quadratic}
 |Q_F(x)|=|Q_F(0)|+l_Fx
               -\tfrac12(\cot\theta_-+\cot\theta_+)x^2 .
\end{equation}
This formula applies throughout the corresponding displacement interval.
\end{lemma}
\begin{proof}
Write \(l\) for the common length in the actual cells. In
\eqref{eq:mixedper}, only one term changes for each cell. Thus
\begin{equation}\label{eq:shift}
 P_M(F)+xl\ \ge\ \mathcal P_K(F)+xl
          =2V(F,Q_F(x))\ge 2\sqrt{|Q_F(x)|}.
\end{equation}
Division by \(r,s\) cancels \(zl\) against \(-zl\), proving
\eqref{eq:pair}. At signed displacement \(x\), elementary right
triangles at the endpoints give the moving side length
\(l_F-x(\cot\theta_-+\cot\theta_+)\). Integrating this length gives
\eqref{eq:quadratic}. Until a side length reaches zero, the cyclic
list of supporting lines persists. Indeed the consecutive
intersections form a closed polygonal path with positive side
lengths in the original cyclic directions, hence a convex polygon
with precisely those support lines.
\end{proof}
The derivative at \(z=0\) of the right side of \eqref{eq:pair} is
\(l_C/\sqrt{|Q_C(0)|}-l_{C'}/\sqrt{|Q_{C'}(0)|}\). These are the
two side lengths after area normalization. If they differ, choosing
the sign of \(z\) gives a strict improvement over the sum of the
two undisplaced bounds. The choice \(K=W\) uses the normed
perimeter directly. The choice \(K=D\subset W\) gives an estimate
through Euclidean perimeter even when a cell has a rotated normal
system.

The inward displacement bound used throughout the paper is
\begin{equation}\label{eq:reverse}
 l\le\frac{P_M(C)-2\sqrt{A_k-Ux-V_0x^2}}x
 \quad\text{if}\quad l_0\le U,\quad
          (\cot\alpha+\cot\beta)/2\le V_0 .
\end{equation}
We use it for \(0<x<1\) and positive radicand.
The contracted intersection contains \((1-x)D\). At depth \(y\)
in the removed strip, the two fixed neighboring half-planes give a
section interval of length \(l_0+y(\cot\alpha+\cot\beta)\). This
interval is nonempty for \(0\le y\le x\): the segment from the origin
to any point of \(W\) touching the displaced support's original line
contains a point at each such depth and lies in the neighboring
half-planes. The other supports can only shorten the actual section.
Integration therefore gives removed area at most \(Ux+V_0x^2\).
Even if some lines cease to bound sides, the new support values
are at most the prescribed ones. Hence \(P_M(C)-xl\ge 2V(C,Q_C(-x))\ge2\sqrt{|Q_C(-x)|}\),
which proves \eqref{eq:reverse}. Here the auxiliary body is \(W\), assumed to contain the unit disk.

\section{The cost of prescribing one normal}\label{sec:directions}
From now until the end of the counting argument let \(W=W_0\).
Choose axes so that the normal angles of its sides are the
multiples of \(q=\pi/4\). Write \(t=\tan(q/2)=\sqrt2-1\).
The regular-octagon area profile \cite[Lemma~3.2]{LW} is
\begin{equation}\label{eq:octprofile}
 |W|=8t,\qquad A_k=8t+(8-k)t^2\quad(4\le k\le8).
\end{equation}
The distance \(d\) of a normal angle from \(q\ZZ\) belongs to
\([0,q/2]\), and the corresponding support value of \(W\) is
\[
              p(d)=\cos d+t\sin d .
\]
For a cell with \(k\) graph edges write \(\sigma=P_M(C)-u_k\).
If \(k\ge4\) and \(\sigma<u_{k-1}-u_k\), all \(k\) edges are genuine
and all the defining inequalities of \(C^*\) give genuine sides,
by \eqref{eq:cell}.

If the actual exterior turns of the cell are \(\theta_i\), with a
zero for each flat angle, put
\[
 T=\sum_i\tan(\theta_i/2).
\]
This is the area of the polygon with the distinct prescribed
normals tangent to \(D\), by decomposition into right triangles.
It is contained in \(C^*\), so
\begin{equation}\label{eq:T}
               P_M(C)\ge 2\sqrt{|C^*|}\ge 2\sqrt T .
\end{equation}
The same formula for \(T\) applies to any cyclic list of supporting
normals with gaps less than \(\pi\).

\subsection*{Two local observations}
\begin{figure}[ht]
\centering
\begin{tikzpicture}[font=\small,line cap=round,line join=round]
\begin{scope}[scale=1.65,xshift=-1.85cm]
\filldraw[fill=blue!5,draw=blue!55!black,thick]
 (-.41421,-1)--(.41421,-1)--(1,-.41421)--(1,.41421)--
 (.41421,1)--(-.41421,1)--(-1,.41421)--(-1,-.41421)--cycle;
\filldraw[fill=green!18,draw=green!40!black,thick]
 (1,-.41421)--(1.285,.0)--(1,.41421)--cycle;
\draw[dashed] (0,0)--(1.285,0);
\draw[blue!55!black,thick] (1,-.41421)--(1,.41421);
\node at (0,-.36) {\(W\)};
\node[above right] at (1.255,0) {\(\scriptstyle 1+t\tan b\)};
\node[below] at (.03,-1.35) {cap at a missing normal};
\end{scope}
\begin{scope}[scale=2.1,xshift=.95cm,yshift=-.24cm]
\fill[blue!5] (-.15,1)--(.41421,1)--(1,.41421)--(1,-.41421)
             --(.6,-.81421)--(-.15,-.81421)--cycle;
\fill[green!20] (1,.41421)--(1,-.41421)--(1.19117,-.22304)--cycle;
\fill[orange!28] (1,.41421)--(1,1)--(.82426,1)--cycle;
\draw[blue!55!black,thick] (-.15,1)--(.41421,1)--(1,.41421)--
 (1,-.41421)--(.6,-.81421);
\draw[gray] (.41421,1)--(1.28,1) (1,-.41421)--(1.44,.02579);
\draw[dashed] (1,-.52)--(1,1.1);
\draw[very thick,green!35!black] (.82426,1)--(1.19117,-.22304);
\fill (1,.41421) circle (.85pt);
\node[right] at (1.03,.43) {\((1,t)\)};
\node[above] at (.44,1) {\(y=1\)};
\node at (.34,.01) {\(W\)};
\node[right] at (1.13,-.41) {\(x-y=\sqrt2\)};
\node[below] at (.74,-.82) {tilt through the contact};
\end{scope}
\end{tikzpicture}
\caption{Left, the cap apex is on the horizontal axis at the
indicated distance from the origin. Right, tilting \(x=1\) to
\(x+vy=1+tv\) adds the lower triangle and removes the upper one.
Their area difference is \(f(d)\) in Lemma~\ref{lem:fixed}.}
\label{fig:normal}
\end{figure}
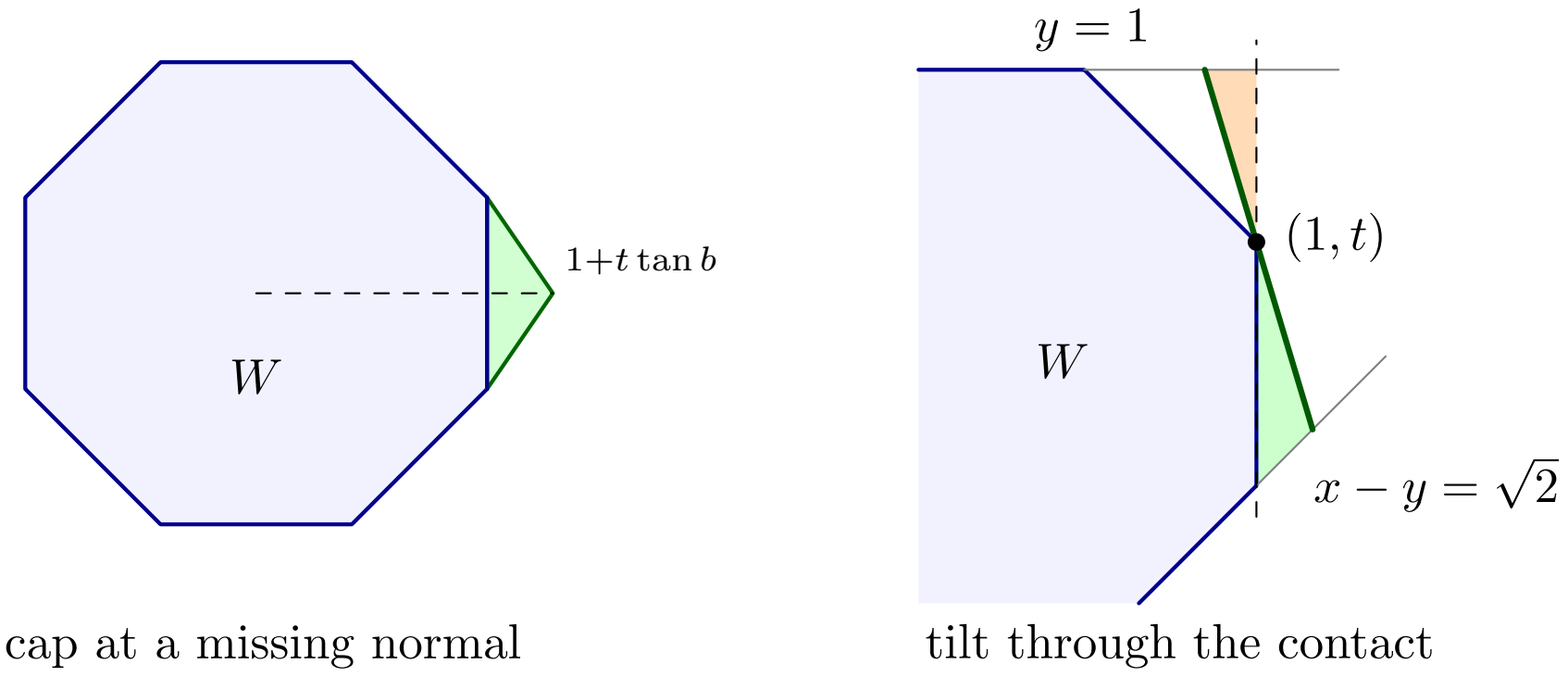

First, if no listed normal is at angular distance less than
\(b\in[0,q]\) from a side normal of \(W\), the enclosure contains
a triangle on that side of area \(t^2\tan b\), exterior to \(W\).
For the side \(x=1\) take the apex \((1+t\tan b,0)\).
The support in direction \((\cos\theta,\sin\theta)\) is at least
\(\cos\theta+t|\sin\theta|\), by the two endpoints of the side.
This proves the assertion for \(\cos\theta>0\), and the other
directions impose no restriction on the apex. Triangles from
different sides have disjoint interiors, since an interior point
projects to the relative interior of the base under nearest-point
projection onto \(W\). We call these triangles caps. In particular
a missing grid normal at distance at least \(q\) costs \(t^2\).
Figure~\ref{fig:normal} shows this construction and the effect of
prescribing a tilted support.

Second, we recall the rotation calculation in
\cite[Lemma~3.1]{LW}. Call a supporting side \emph{flush} if it
contains a side of \(W\). Suppose a side touches \(W\) at just one
vertex. Use local coordinates with this vertex at the origin,
the polygon below the horizontal side, and the endpoints at
\((-a,0),(b,0)\), with \(a,b\ge0\). Let \(\alpha,\beta\) be
the exterior turns at the left and right ends. For a small rotation
through angle \(\arctan s\), the line \(y=sx\) meets its neighbors
at abscissae \(-a/(1-s\cot\alpha)\) and \(b/(1+s\cot\beta)\).
Subtracting the signed areas of the two triangles gives
\begin{equation}\label{eq:rotate}
 |Q(s)|-|Q(0)|=\frac{s}{2}
       \left(\frac{b^2}{1+s\cot\beta}-\frac{a^2}{1-s\cot\alpha}\right).
\end{equation}
Both signs are possible since the normal belongs to the interior
of the vertex's normal cone and all side lengths are positive.
Minimality would imply \(a=b>0\) by the linear term. If
\(\alpha+\beta<\pi\), then
\(\cot\alpha+\cot\beta=\sin(\alpha+\beta)/(\sin\alpha\sin\beta)>0\).
The right side would be negative for small \(s\ne0\).
Thus in a minimum enclosure each freely movable side whose two
neighboring normals span less than \(\pi\) across it must be flush.

We use area minimization with one prescribed supporting normal,
or two prescribed consecutive normals. Such minima exist in the
class of intersections of \(k\) supporting half-planes, allowing
repetitions. Indeed, bounded area and containment of \(D\) give a
uniform radius bound, by taking a diameter of \(D\) perpendicular
to a radius to any point as a triangle base. Pass to a convergent
subsequence of ordered normal lists with the prescribed positions
fixed. No limiting gap can reach \(\pi\), since the intersections
of the disk tangents would escape every bounded set. The half-plane
intersections converge in Hausdorff distance, by the common inner
disk and convergence of the inequalities. More explicitly, all
limit points satisfy the limiting inequalities, and contracting
the limiting polygon about zero by any factor less than one gives
strict inequalities, hence eventual inclusion. Below we only need
minima of area less than \(A_{k-1}\), which rules out repetitions
and redundant constraints.

\subsection*{Interleaving for pentagons and heptagons}
Let \(k\in\{5,7\}\) and let \(Q\) be a bounded intersection of \(k\) supporting half-planes
of \(W\). Take the eight copies of this list obtained by rotations
through multiples of \(q\). Order the resulting \(8k\) entries
by outward normal angle \(\beta_i\), with multiplicities. The
same indexed entries retain their original rotation labels in
both counts below; ties can be put in any order because they
represent identical half-planes. Use a lifted cyclic list with \(\beta_{i+8k}=\beta_i+2\pi\).
Each half-open sector of width \(q\) contains \(k\) entries,
so \(\beta_{i+k}=\beta_i+q\). For each residue \(r\) modulo eight
intersect the half-planes at positions congruent to \(r\), obtaining
\(Q_r\).

\begin{lemma}\label{lem:interleave}
For \(k=5,7\) the polygons \(Q_r\) are bounded rotations of one
another and each has area at most \(|Q|\). Their consecutive normal
gaps belong to \([q,2q]\). If the original angles have at least
two different residues modulo \(q\), every span across a middle
entry of an interleaved list is strictly less than \(\pi\).
\end{lemma}
\begin{proof}
A point \(x\) is excluded by a half-plane of normal \(u\) exactly
when \(\langle u,x-y\rangle>0\) for every \(y\in W\). These
directions form an angular interval, since they are the unit
vectors of a convex cone of strict separating directions contained
in an open semicircle, when nonempty. Thus the excluding entries
form one cyclic block. Tied entries give identical half-planes,
and a point on a support line belongs to its closed half-plane.
A block of \(f\) entries meets exactly \(\min(f,8)\) residue classes.
At most this many original rotations exclude \(x\). Consequently
\[
        \sum_{r=0}^7{\bf1}_{Q_r}(x)
             \le\sum_{j=0}^7{\bf1}_{R_{jq}Q}(x),
\]
where \(R_\theta\) denotes rotation through \(\theta\).
Outside the bounded union on the right all the new indicators
vanish. Integration gives \(\sum_r|Q_r|\le8|Q|\).
Rotation through \(q\) shifts positions by \(k\), so it acts
transitively on the eight lists since \(\gcd(k,8)=1\).

The gap assertion follows from \(k<8<2k\). For three successive
entries \(i,i+8,i+16\), the outer span for \(k=7\) is at most
\(\beta_{i+21}-\beta_i=3q\). For \(k=5\) it is
\(3q+\beta_{i+1}-\beta_i\). When the list has at least two residues
modulo \(q\), every gap of the combined list is strictly less
than \(q\). This proves the last assertion.
\end{proof}

\begin{lemma}\label{lem:fixed}
Let \(Q\) be an enclosure of \(W\) by \(k=5\) or \(7\) supporting
half-planes, including one whose normal is at distance \(d\)
from \(q\ZZ\). Then
\begin{equation}\label{eq:fixed}
          |Q|\ge A_k+f(d),\qquad
          f(d)=t^2\,\frac{v(1-v)}{1+v},\quad v=\tan d .
\end{equation}
For \(k=6\), every enclosure of area less than \(A_6+.0125\)
has all its listed normals at distance less than \(.125\) from
\(q\ZZ\).
\end{lemma}
\begin{proof}
First take \(k=5,7\). The function \(f\) increases on \([0,q/2]\),
since \(1-2v-v^2\ge0\) for \(0\le v\le t\).
It vanishes at zero and is at most \(t^4<t^2\).
The claim is immediate for \(d=0\) or \(|Q|\ge A_{k-1}=A_k+t^2\).
Otherwise minimize with the given normal. Apply Lemma~\ref{lem:interleave} to
a minimizer and select the new list containing the prescribed
entry from the unrotated copy. Its area cannot increase. Hence it
too is a minimizer for the prescribed normal. Its area is strictly
less than \(A_{k-1}\), so all \(k\) constraints are active, including
the prescribed half-plane. The condition on interleaved gaps is a
property of the selected list, not a restriction on the constrained
class. Small rotations of a free active line keep all side lengths
positive, and keep the prescribed support fixed, so the rotation
test is valid in that class.

If all angles have one residue modulo \(q\), all offsets are
\(p(d)\), and the interleaved gaps are \(q,2q\). The area is
\(p(d)^2A_k\), which is at least \(A_k+f(d)\), since
\[
                 p(d)^2-1=\frac{2tv(1-v)}{1+v^2}.
\]
Otherwise every free side of the selected list is flush by
\eqref{eq:rotate} and the strict span inequality. By reflection
and rotation take the prescribed angle to be \(d\in(0,q/2]\).
The preceding grid angle lies in \([d-2q,d-q]\), and the
following grid angle in \([d+q,d+2q]\). Since \(0<d\le q/2\),
these intervals contain exactly the grid angles \(-q\) and \(2q\),
respectively.
Replacing the prescribed line by \(x=1\) gives the balanced grid
gaps \(q,2q\) and area \(A_k\). The consecutive neighboring lines
are \(x-y=\sqrt2\) and \(y=1\). Replacing \(x=1\) by
\(x+vy=1+tv\) adds the signed area
\[
            \frac v2\left(\frac{(2t)^2}{1+v}-(1-t)^2\right)
                    =f(d),
\]
Indeed the line along \(y=1\) moves its endpoint leftwards by
\(v(1-t)\), and along \(x-y=\sqrt2\) it moves the lower endpoint
rightwards by \(2tv/(1+v)\). The corresponding vertical heights
measured on \(x=1\) are \(1-t\) and \(2t\). This gives the two signed
areas in Figure~\ref{fig:normal} and proves \eqref{eq:fixed}.

For \(k=6\) prescribe any offending normal, with \(d\ge .125\),
and suppose the minimum with that normal is less than \(A_6+.0125\).
If two consecutive gaps have sum \(s\ge\pi\), convexity of tangent gives
\[
  T\ge 2\tan(s/4)+4\tan((2\pi-s)/8)
       \ge2+4t=A_6 .
\]
In this case every gap is greater than \(.4\). If a gap at most
\(.4\) belonged to the pair, its partner would contribute at
least \(\cot(.2)\) to \(T\). If it lay among the other four, then
\[
                 T\ge2+\tan(.2)+3\tan((\pi-.4)/6)>3.6776 .
\]
For the first displayed Jensen comparison, the derivative in \(s\)
is \(\frac12[\sec^2(s/4)-\sec^2((2\pi-s)/8)]\ge0\).
For a fixed small gap \(e\le.4\) outside the pair, use
\(2\tan(s/4)+\tan(e/2)+3\tan((2\pi-s-e)/6)\).
Its derivative in \(s\) is nonnegative because
\(s/4\ge(2\pi-s-e)/6\); at \(s=\pi\) its derivative in \(e\) is
nonpositive because \(e/2\le(\pi-e)/6\). These comparisons apply
on the feasible angle interval in \([0,\pi/2)\). Both bounds
contradict \(T<A_6+.0125\).

Starting from the disk tangents, move the prescribed line outward
by \(.043<p(.125)-1\). The resulting polygon lies in the minimizer.
The moving side starts at length at least \(2\tan(.2)\) and loses
at most \(2(.043)\cot(.4)\), while its neighbors lengthen.
Equation~\eqref{eq:quadratic} therefore gives an area increase
at least
\[
             2(.043)\tan(.2)-(.043)^2\cot(.4)>.013,
\]
again impossible since \(T\ge A_6\).

Thus every neighboring span is less than \(\pi\), and the five
free sides are flush. Let \(jq\) be the span between the two
flush neighbors across the prescribed line. Then \(j\le3\).
The other four gaps omit \(4-j\) grid normals, each contributing
a full cap of area \(t^2\). This rules out \(j=1\). If \(j=2\),
the one grid normal inside the span is at distance at least \(d\)
from all listed normals. Its additional cap has area at least
\(t^2\tan(.125)>.021\), which is impossible.

For \(j=3\) measure the prescribed angle from the left neighbor,
reflecting if needed so that it lies in \((0,3q/2]\).
If it is less than \(q\), the internal grid directions \(q,2q\)
give caps of areas at least \(t^2\tan d,t^2\), again impossible.
Otherwise the angle is \(q+d\). The other four gaps consist of
three single steps and one double step. The preceding two-triangle
calculation gives area \(A_6+f(d)\), with \(f(.125)>.016\),
a final contradiction.
\end{proof}

\begin{corollary}\label{cor:flush}
For \(k=5,6,7\) every minimum-area enclosing \(k\)-gon is flush
on all sides and its normal gaps are \(q,2q\). Conversely all
such lists minimize. The unit-area polygons attaining \(u_k\)
are their area-one homothets, up to translation.
\end{corollary}
\begin{proof}
In a minimizer every line supports \(W\), since a slack side could
be pushed inward. Apply \eqref{eq:fixed} separately to each normal for \(k=5,7\).
For \(k=6\), if any neighboring span is at least \(\pi\), the
first Jensen comparison in Lemma~\ref{lem:fixed} is an equality.
It forces the two paired gaps to equal \(\pi/2\) and the other
four to equal \(\pi/4\). The disk-tangent polygon then has area
\(A_6\), so it equals the enclosure, and all its genuine support
offsets are one. Otherwise every span is less than \(\pi\), and
\eqref{eq:rotate} forces each freely movable side to be flush.
All gaps are now positive multiples of \(q\) less than \(\pi\).
The area is the sum of the tangents of the half-gaps. Strict
convexity of tangent makes this sum least exactly when the step
counts differ by at most one. The last assertion follows from
equality in the mixed-area inequality \eqref{eq:cell}.
\end{proof}

\noindent For the four--eight interface bound below set \(\eta=11/2500\).
\begin{lemma}\label{lem:length}
Set \(L=41/50\). A unit-area quadrilateral with an edge of length
at most \(L\) has Euclidean perimeter greater than \(4+4\eta\).
A unit-area octagon with an edge of length at least \(L\) has
Euclidean perimeter greater than \(u_8+8\eta\).
Both bounds also hold for the indicated side lists with straight
angles.
\end{lemma}
\begin{proof}
For a quadrilateral of semiperimeter \(z\) and side lengths
\(l,b,c,d\), the quadrilateral area formula of Bretschneider and
arithmetic--geometric mean give
\[
 1\le(z-l)(z-b)(z-c)(z-d)
       \le(z-l)\big((z+l)/3\big)^3 .
\]
The area inequality holds also for a straight angle by continuity
as a non-strict inequality. The numerical comparison below has a
fixed strict margin. Here \(z\ge2\) by the square isoperimetric bound. For \(l\le L\)
the last expression increases with \(z\) and \(l\), since \(2l<z\).
At \(z=2+2\eta\) and \(l=L\) it is less than \(0.998\).
Hence \(2z>4+4\eta\).

For an octagon with side length \(l\), erect an outward isosceles
triangle on that side, of height \(l\tan(\pi/9)/2\). The added area
is \(l^2\tan(\pi/9)/4\), and the perimeter increase is
\(l(\sec(\pi/9)-1)\). The triangle and polygon lie in opposite
support half-planes and meet exactly along the base, even when the
base is a subsegment of a straight side. Their convex
hull uses only the original vertices and the new apex, hence at most
nine vertices. The triangle inequality bounds the hull perimeter
by the perimeter of the union, and the hull contains the full added
area. Apply the Euclidean polygonal isoperimetric
inequality to the hull. With \(t=\tan(\pi/9)\) this gives
\[
 \per(C)\ge\Phi(l)
 =2\sqrt{9t}\sqrt{1+tl^2/4}-(\sqrt{1+t^2}-1)l.
\]
This function is convex. Direct bounds give
\(\Phi'(L)>0.197\), \(\Phi(L)>3.67625\), and \(u_8<3.64073\).
Thus for \(l\ge L\), \(\Phi(l)\ge\Phi(L)>u_8+8\eta\).
\end{proof}

\section{Long graph edges and nearly flat angles}\label{sec:local}
For the proof with \(W=W_0\) set
\[
 \gamma=\frac{h-u_8}{2},\qquad m(k)=h+\gamma(6-k),\qquad
 c=.00324,\qquad L_*=.93.
\]
We call a graph edge \emph{long} if its Euclidean length is at least
\(L_*\), and call a vertex incidence \emph{nearly flat} if the
exterior turn of the cell there is at most \(.2\) radians.
The following comparisons explain the choice of \(c\).
\begin{equation}\label{eq:budgets}
\begin{gathered}
  .091930<\gamma<.091931,\qquad .008442<m(4)-u_4<.008443,\\
  .003238<m(5)-u_5<.003239<c,\qquad
  .001131<u_7-m(7)<.001132 .
\end{gathered}
\end{equation}
At six and eight we have equality \(m(k)=u_k\). At every other
\(k\) except four and five we have \(m(k)<u_k\).
We give rational checks for the estimates in
Appendix~\ref{app:cert}.

\subsection*{The cost of nearly flat angles}
If \(j\) of the \(k\) turns are at most \(.2\), Jensen's inequality
in \eqref{eq:T} gives
\begin{equation}\label{eq:jensen}
 P_M(C)\ge
  2\sqrt{j\tan(.1)+(k-j)\tan\big((2\pi-.2j)/(2(k-j))\big)} .
\end{equation}
Here we use the formula only when \(.2<2\pi/k\) and the displayed
half-angle is less than \(\pi/2\). For fixed sum of the \(j\)
small turns, average within each group. Increasing this sum up
to \(.2j\) reduces the lower bound. The resulting strict lower
bounds for \(\sigma=P_M(C)-u_k\) are
\begin{equation}\label{eq:flat-table}
\begin{array}{c|ccccc}
 j\ \backslash\ k&4&5&6&7&8\\ \hline
 1 & .43 & .039 & * & * & .019\\
 2 &     & .41  & .084 & .027 & .048\\
 3 &     &      &      & .135 & .097
\end{array}
\end{equation}
The two starred cases require the actual supports of \(W\).

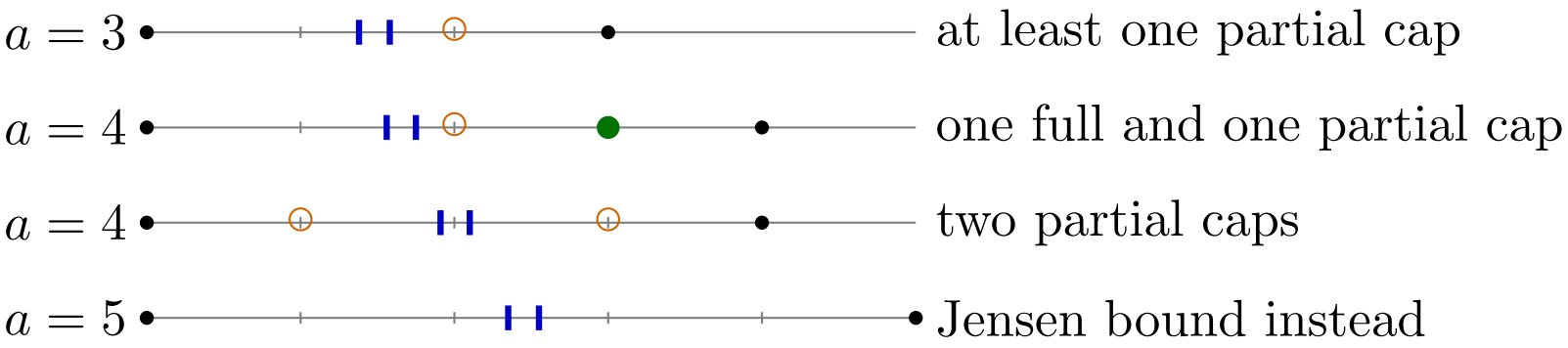
\begin{figure}[ht]
\centering
\begin{tikzpicture}[x=1.04cm,y=0.56cm,font=\small]
\draw[gray] (0,0)--(5,0);
\draw[gray] (0,-1.15)--(5,-1.15);
\draw[gray] (0,-2.30)--(5,-2.30);
\draw[gray] (0,-3.45)--(5,-3.45);
\foreach \row/\a in {0/3,-1.15/4,-2.30/4,-3.45/5} {
 \foreach \x in {0,...,\a} \draw[gray] (\x,\row-.07)--(\x,\row+.07);
 \fill (0,\row) circle (1.35pt) (\a,\row) circle (1.35pt);
}
\foreach \x/\y in {1.38/0,1.58/0,1.56/-1.15,1.75/-1.15,1.91/-2.30,2.1/-2.30,2.35/-3.45,2.55/-3.45}
 \draw[blue!75!black,very thick] (\x,\y-.15)--(\x,\y+.15);
\draw[orange!80!black] (2,.04) circle (2.1pt);
\draw[orange!80!black] (2,-1.11) circle (2.1pt);
\fill[green!45!black] (3,-1.15) circle (2.2pt);
\draw[orange!80!black] (1,-2.26) circle (2.1pt);
\draw[orange!80!black] (3,-2.26) circle (2.1pt);
\node[left] at (0,0) {\(a=3\)};
\node[left] at (0,-1.15) {\(a=4\)};
\node[left] at (0,-2.30) {\(a=4\)};
\node[left] at (0,-3.45) {\(a=5\)};
\node[right] at (5,0) {at least one partial cap};
\node[right] at (5,-1.15) {one full and one partial cap};
\node[right] at (5,-2.30) {two partial caps};
\node[right] at (5,-3.45) {Jensen bound instead};
\end{tikzpicture}
\caption{Normal angles between the two neighboring flush normals,
in units of \(q\). Blue ticks represent the prescribed pair and
not exact angles. Open circles indicate partial caps in representative
configurations, the solid green mark a full cap. When either of two
grid normals could give the stated partial cap, the figure shows one
choice. Only the caps strictly inside the flank interval are shown.}
\label{fig:flatcaps}
\end{figure}

\begin{lemma}\label{lem:flat}
If \(k=6\) or \(7\) and at least one incidence is nearly flat, then
\(\sigma\ge .017\).
\end{lemma}
\begin{proof}
Suppose \(\sigma<.017\). All graph edges are genuine and
\[
 |C^*|\le A_k+u_k(.017)/2+(.017)^2/4<A_k+.034.
\]
Prescribe the two consecutive normals at the nearly flat angle,
with gap \(\tau\le.2\). Minimize the area of an enclosure by \(k\)
supporting lines keeping these two normals consecutive. All sides
remain genuine, since \(A_{k-1}-A_k=t^2>.034\).

Every pair of consecutive gaps has sum less than \(\pi\).
Indeed, for \(k=7\) a sum at least \(\pi\) gives
\(T\ge 2+5\tan(\pi/10)>3.62\) by convexity. For \(k=6\) a pair
containing \(\tau\) would have a partner at least \(\pi-.2\).
A pair avoiding \(\tau\) gives, as in Lemma~\ref{lem:fixed},
\(T\ge2+\tan(.1)+3\tan((\pi-.2)/6)>3.70\).
These bounds exceed \(A_k+.034\).
All the active angles have positive gaps. An adequately small
rotation of any free line preserves their cyclic order and hence
the consecutiveness of the two fixed supports. Thus all \(k-2\)
free supports are flush by \eqref{eq:rotate}.

Let \(aq\) be the span from the preceding flush normal to the
following flush normal through the prescribed pair. Put the two
flanking normals at \(0\) and \(aq\), so the pair lies at \(x,x+\tau\)
strictly between them. The other \(k-3\) gaps give \(11-k-a\)
missing grid directions with a full cap of area \(t^2\) each.
This excludes \(a\le2\). Also \(a\le 11-k\). If \(a=5\), then
\(k=6\) and
\[
     T\ge 2\tan((5q-.2)/4)+\tan(.1)+3t>4.03.
\]
Here the two flanking gaps sum to \(5q-\tau\), and the Jensen
bound decreases up to \(\tau=.2\).

If \(a=3\), the exterior caps already give \(A_k\) together with
\(W\). At least one of the directions \(q,2q\) is at distance
at least \((q-.2)/2\) from both prescribed normals. Otherwise
their separation would be greater than \(.2\). Its extra cap
has area at least \(t^2\tan((q-.2)/2)>.051\).

Finally let \(a=4\), and reflect if necessary so that
\(x+\tau/2\le2q\). If \(x+\tau\le2q\), the direction \(3q\)
gives a full cap and one of \(q,2q\) gives the extra cap just
estimated. If \(x+\tau>2q\), both \(q,3q\) are at distance at
least \(q-.2\) from every listed normal. Their two caps have
total area at least \(2t^2\tan(q-.2)>t^2+.05\). In either
case the internal caps contribute more than \(t^2+.034\),
whereas the exterior ones contribute \((7-k)t^2\).
All cases contradict the assumed area bound. The internal-cap cases are illustrated in Figure~\ref{fig:flatcaps}.
\end{proof}

\subsection*{Several long sides of one cell}
The outward triangle construction of Lemma~\ref{lem:length} extends
to \(r\) distinct graph edges, even when some lie on one genuine
side. Set \(v=\tan(\pi/(k+r))\). On each selected edge of length
\(l_i\) erect the outward triangle of height \(vl_i/2\).
These triangles have disjoint interiors by nearest-point projection
onto the cell. The boundary of the union traverses their two new
sides in place of each base. The convex hull has at most \(k+r\)
vertices and its perimeter is at most that of this boundary.
Thus, with \(z^2=\sum_i l_i^2/r\), Cauchy--Schwarz gives
\begin{equation}\label{eq:manycaps}
 P_M(C)\ge
   2\sqrt{(k+r)v}\sqrt{1+rvz^2/4}
            -r(\sqrt{1+v^2}-1)z .
\end{equation}
For each pair below the right side is convex in \(z\) and its
derivative at \(L_*\) is positive. Evaluation at \(L_*\) gives
the stated strict lower bounds if at least \(r\) edges are long.
\begin{equation}\label{eq:long-table}
\begin{array}{c|cccc}
 (k,r)&(6,3)&(6,4)&(7,2)&(8,1)\\ \hline
 \text{lower bound for }\sigma&.020&.064&.041&.059
\end{array}
\end{equation}

\subsection*{Normals of cells with small surplus}
Round a normal to the nearest multiple of \(q\), using a lifted
cyclic list and rounding ties upwards. The map
\(\theta\mapsto q\lfloor \theta/q+1/2\rfloor\) is nondecreasing
and commutes with addition of \(\pi\) and \(2\pi\).
A \emph{rounded right angle} means that the rounded exterior turn
is \(2q\). The errors below always refer to the fixed grid of \(W\).

\begin{lemma}\label{lem:grid}
Under each hypothesis in the table all graph edges are genuine
and every normal has distance less than the indicated bound from
the grid.
\begin{equation}\label{eq:gridtable}
\begin{array}{c|rrrrrr}
 k&4&4&5&5&6&7\\ \hline
 \sigma\text{ less than}&.0085&.022&c&3c&2c&.00212\\
 \text{distance bound}&.041&.15&.041&.15&.125&.026
\end{array}
\end{equation}
For \(k=4\) all rounded angles are right. For \(k=5,6,7\) no
rounded turn exceeds \(2q\). In the \(k=5,\ \sigma<c\) and
\(k=7,\ \sigma<.00212\) columns all rounded turns are \(q,2q\).
\end{lemma}
\begin{proof}
All thresholds are less than \(u_{k-1}-u_k\), using the triangle
bound for \(k=4\). For \(k=5,7\), substitution in
\(2\sqrt{A_k+f(d)}-u_k\) from Lemma~\ref{lem:fixed} at the stated
distance bounds gives, respectively, more than \(.00331,.00976\)
and \(.00226\). For \(k=6\), \(\sigma<2c\) implies
\(|C^*|<A_6+.0125\) and that lemma applies directly.

For \(k=4\), \(T\le |C^*|<(4+.022)^2/4<4.0442\).
Each gap \(\theta\) belongs to \((1.25,1.9)\), since
\(\tan(\theta/2)+3\tan((2\pi-\theta)/6)>4.06\) at both
endpoints, with its minimum between them. In the disk-tangent
quadrilateral a side starts at length at least \(2\tan(.625)\).
If a normal has distance at least \(.15\) from the grid,
move that line outward by \(.04<p(.15)-1\). This preserves all
sides and gives area at least
\(4+2(.04)\tan(.625)-(.04)^2\cot(1.25)>4.057\), a contradiction.
For \(\sigma<.0085\) the upper bound is \(4.0171\).
A distance of \(.041\) or more permits displacement
\(.015<p(.041)-1\), giving area greater than \(4.021\).
The gap interval and rounding errors force all four rounded turns
to be \(2q\).

For the remaining columns a turn rounded to three or more steps
would have size at least \(b=3q-.30\). Jensen's inequality then
gives \(T\ge\tan(b/2)+(k-1)\tan((2\pi-b)/(2(k-1)))>3.86\)
for \(k=5,6,7\), contradicting \eqref{eq:T} and the thresholds.
A turn rounded to zero in either of the last two cases specified
in the statement is at most \(2(.041)<.2\). This is excluded
by \eqref{eq:flat-table} and Lemma~\ref{lem:flat}.
\end{proof}

\subsection*{The side that is marked and the side opposite it}
\begin{lemma}\label{lem:long}
The following statements hold with the thresholds of
Lemma~\ref{lem:grid}.
\begin{enumerate}
\item A five-edge cell with \(\sigma<c\) has a long edge with
two rounded right angles. A four-edge cell with \(\sigma<.0085\)
has at least two long edges, and if any edge is short then
\(\sigma>.0025\).
\item Let a long edge with normal at distance less than \(.041\)
from the grid belong to a five-edge cell with \(\sigma<3c\)
or to a six-edge cell with \(\sigma<2c\). At least one of its
ends is a rounded right angle in that cell.
\item A seven-edge cell with \(\sigma<.00212\) has no long edge.
\end{enumerate}
\end{lemma}
\begin{proof}
For the quadrilateral put \(z=\per(C)/2\). If one length is at
most \(L_*\) and \(z\le2.00125\), the estimate in
Lemma~\ref{lem:length} bounds the squared area by
\((z-L_*)((z+L_*)/3)^3<1\). If three lengths are at most \(L_*\),
write \(a\le L_*\) for their mean. The same product bound gives
\[
  1\le (z-a)^3(3a-z)\le(z-L_*)^3(3L_*-z)<1
           \qquad(2\le z\le2.00425).
\]
The product increases with \(a\le L_*<z/2\) and, at \(a=L_*\),
with \(z\) in this interval. This proves both assertions for four.

For the other cells put \(Q=C^*\). Consider the auxiliary side
with normal at angle \(\theta\) and offset \(p\). If its neighbor
has offset \(p'\) and normal gap \(\alpha\), the signed distance
on the line from the foot of the origin to their intersection,
measured toward the neighbor, is
\begin{equation}\label{eq:reach}
                  \frac{p'-p\cos\alpha}{\sin\alpha}.
\end{equation}
The two signed distances add to the auxiliary length \(l_0\).
Use \(l\) for the actual length and \(\alpha,\beta\) for the
two gaps.

A pentagon with \(\sigma<c\) has three rounded right angles,
since the five positive step counts are one or two and sum to
eight. Two of the three are consecutive. Take the intervening
edge. Write the three successive angular errors as \(e_-,e,e_+\),
each of absolute value below \(d_0=.041\). Then
\[
 \cot\alpha+\cot\beta
   =\tan(e_--e)+\tan(e-e_+)
   \le\tan(d_0-e)+\tan(d_0+e)
   \le\tan(2d_0)<.083 .
\]
The last comparison uses convexity on \([0,2d_0]\).
By \eqref{eq:reach}, \(l_0\ge 2-p(d_0)(.083)>1.915\).
Move the supporting line outward by \(x=.15\).
Each adjacent line remains fixed, and its intersection with the
moving line goes away from its own other vertex, increasing that
side's length by \(x/\sin\alpha\) or \(x/\sin\beta\).
The moving length is \(l_0-x(\cot\alpha+\cot\beta)>0\) throughout.
These three lengths stay positive and every other vertex stays fixed:
the displaced list remains the side list, by continuation up to the
first possible side collapse.
Equations \eqref{eq:shift} and \eqref{eq:quadratic} give
\begin{equation}\label{eq:sender}
 l\ge\frac{2\sqrt{A_5+1.915x-.083x^2/2}-u_5-c}{x}
       >.936>L_* .
\end{equation}

For assertion (2), a zero rounded turn at an endpoint would have
size at most \(.15+.041<.2\), excluded by \eqref{eq:flat-table}
and Lemma~\ref{lem:flat}. If neither rounded end is right, both
turns must therefore round to \(q\). They belong to
\([q-.191,q+.191]\), and the support values are in \([1,1.051]\).
Each term of \eqref{eq:reach} is at most
\((1.051-\cos(q+.191))/\sin(q+.191)<.66\), since
\((B-\cos\theta)/\sin\theta\) increases where \(B\cos\theta<1\).
Also \(\cot(q-.191)<1.55\). In \eqref{eq:reverse} take
\(U=1.32,\ V_0=1.55,\ x=.1\). The upper bound is less than
\(.86\) for \(k=5\) and \(.85\) for \(k=6\), a contradiction.

For assertion (3), a heptagon in the stated range has one
two-step turn and six single steps. At least one turn at the
chosen edge is a single step after rounding. The original gaps
are within \(.052\) of their rounded values, and \(p,p'\in[1,1.011]\).
For a single step the reach is at most
\(\tan(q/2+.026)+.011/\sin(q-.052)<.463\).
For a double step it is at most
\(\tan(q+.026)+.011/\sin(q-.052)<1.072\).
These estimates follow by writing the numerator in
\eqref{eq:reach} as \(p'-1+1-\cos\alpha+(1-p)\cos\alpha\).
For an obtuse gap, one can instead bound the last two offset
errors together by \(.011(1+\sin(.052))\), and use
\(\sin\alpha\ge\cos(.052)\). This gives the same double-step
bound. Since \(\cot(q-.052)<1.12\), take
\(U=1.55,\ V_0=1.12,\ x=.06\) in \eqref{eq:reverse}.
The result is \(l<.91<L_*\).
\end{proof}

\section{Counting the marks}\label{sec:account}
We now use the estimates together. For a disk or ellipse patch
as in Lemma~\ref{lem:euler} write \(N_i\) for the number of cells
with \(i\) graph edges, put \(N=\sum_i N_i\), and set
\[
           H=\sum_{i\ne6,8}N_i,\qquad \zeta=10^{-6}.
\]
\begin{theorem}\label{thm:sum}
For \(W=W_0\) the patch satisfies
\begin{equation}\label{eq:sum}
 \sum_C\big(P_M(C)-h\big)
       \ge \zeta H+(2\gamma-8c)X-O(R).
\end{equation}
The same bound holds if the summands of all six-edge cells
receiving no charge in the proof are omitted. Alternatively, if only
uncharged six-edge cells with six genuine sides are omitted, the
right-hand side can be increased by \(.03D_6\), where \(D_6\)
counts six-edge cells with a subdivided side.
\end{theorem}

\begin{proof}
A mark is an ordered pair \((C,e)\) consisting of a cell and
one of its graph edges. Use the following rule.
\begin{itemize}
\item Each four-edge cell with \(\sigma<.0085\) marks all its long edges.
\item Each five-edge cell with \(\sigma<c\) marks exactly one long
edge having two rounded right angles. Lemma~\ref{lem:long} gives
at least one such edge.
\end{itemize}
No other cell makes a mark. A marking cell has no subdivided
side, so every marked edge is a whole genuine side of that cell.
Both endpoints are rounded right angles in the marking cell.
Different marks on the same graph edge are kept distinct.

Discard marks with an endpoint on the boundary of the patch,
including any endpoint incident to an exterior cell. This costs
\(O(R)\) by Lemma~\ref{lem:euler}. Discard also marks with an
endpoint of degree \(d\ge4\). Each of the \(d\) sectors can
contribute at most two marks at that endpoint. Hence this costs
at most \(8X\), since \(2d\le8(d-3)\).

For every surviving mark \((C,e)\), let \(F\) be the opposite
cell along \(e\). Assign a charge of size \(c\) to \(F\), unless one
of the following thresholds applies.
\begin{equation}\label{eq:transfer}
 \begin{array}{c|ccc}
 k(F)&4&5&6\\ \hline
 \sigma(F)\text{ less than}&.022&3c&2c .
 \end{array}
\end{equation}
In any of these cases there is a rounded right angle of \(F\)
at some endpoint \(v\) of \(e\). Indeed, the normal along \(e\)
in \(F\) is opposite the marked normal in \(C\), so its distance
from the grid is below \(.041\). Apply Lemmas~\ref{lem:grid}
and~\ref{lem:long}. Choose one such endpoint and assign the charge
to the third cell at \(v\).

This third cell has a nearly flat incidence at \(v\).
The two rays bounding it are the other two graph edges at
the vertex. Both round to lines perpendicular to the shared
edge's rounded direction, and the rays point oppositely after
rounding. Indeed, the two sectors on the shared ray each round
to a right angle, on opposite sides of it. The errors in the two
outer rays are less than \(.041\) and \(.15\), respectively.
More explicitly, lift the directed angles \(a<e<b\) of the
outer rays and the common ray in their cyclic order. If \(\mathcal R\)
rounds directed angles to the nearest grid ray, equivariance
under reversal identifies the common rounded ray in the two
comparisons. Equivariance under quarter-turn passes from rounded
normals to rounded rays.
Thus \(\mathcal R(e)-\mathcal R(a)=\mathcal R(b)-\mathcal R(e)=\pi/2\),
so \(b-a-\pi=(b-\mathcal R(b))-(a-\mathcal R(a))\).
The error on the shared ray cancels, giving
\(0\le b-a-\pi<.041+.15=.191\); the lower bound is the
convexity of the third sector. In the redirected case the
small-surplus thresholds exclude a subdivided side of \(F\),
so \(e\) is genuine in both \(C\) and \(F\). A direct recipient
outside those thresholds can see \(e\) as part of a genuine
side. The third cell in a redirection can have a T-junction,
at which its angle is exactly \(\pi\).
See Figure~\ref{fig:transfer}.

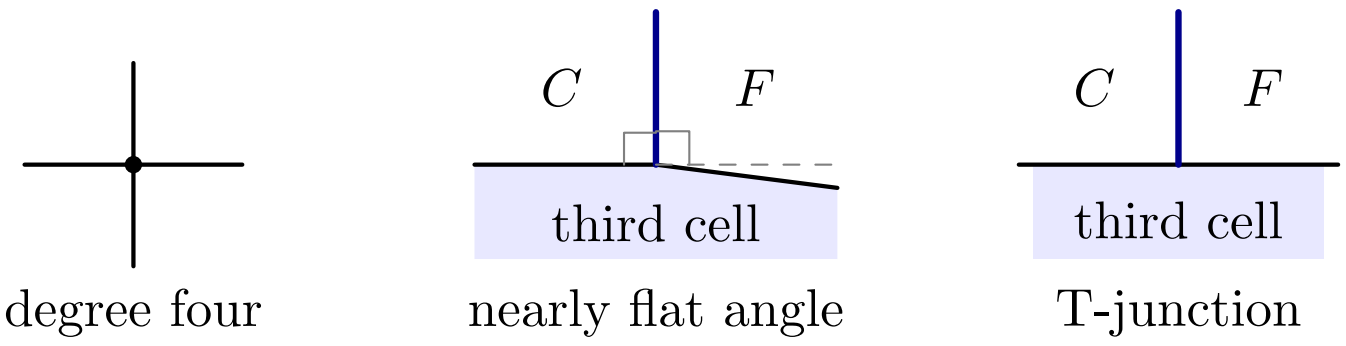
\begin{figure}[ht]
\centering
\begin{tikzpicture}[font=\small,line cap=round,line join=round,scale=.96]
\begin{scope}[xshift=-3.6cm]
\draw[thick] (-.75,0)--(.75,0) (0,-.7)--(0,.7);
\fill (0,0) circle (1.7pt);
\node at (0,-1.02) {degree four};
\end{scope}
\begin{scope}
\fill[blue!9] (-1.25,0)--(0,0)--(1.25,-.16)--(1.25,-.65)--(-1.25,-.65)--cycle;
\draw[thick] (-1.25,0)--(0,0)--(1.25,-.16);
\draw[very thick,blue!55!black] (0,0)--(0,1.05);
\draw[dashed,gray] (0,0)--(1.25,0);
\draw[gray] (-.22,0)--(-.22,.22)--(0,.22);
\draw[gray] (0,.23)--(.23,.23)--(.23,0);
\node at (-.65,.53) {\(C\)}; \node at (.68,.53) {\(F\)};
\node at (0,-.40) {third cell};
\node at (0,-1.02) {nearly flat angle};
\end{scope}
\begin{scope}[xshift=3.6cm]
\fill[blue!9] (-1,0) rectangle (1,-.65);
\draw[thick] (-1.1,0)--(1.1,0);
\draw[very thick,blue!55!black] (0,0)--(0,1.05);
\node at (-.58,.53) {\(C\)}; \node at (.58,.53) {\(F\)};
\node at (0,-.38) {third cell};
\node at (0,-1.02) {T-junction};
\end{scope}
\end{tikzpicture}
\caption{At a vertex of degree at least four the incident marks
are discarded. In the two trivalent examples the blue edge is
marked and both incident sectors round to right angles. The lower
cell receives the charge at this vertex.}
\label{fig:transfer}
\end{figure}

For a cell \(F\) let \(s\) be the number of marks it makes
\emph{before} any discards. Let \(r\) be the number of charges
received directly across its edges and \(b\) the number received
as third cell at a vertex. There is at most one incoming mark
across a given edge, regardless of whether that edge is a proper
subsegment of a side of \(F\). At a trivalent vertex there is only
one graph edge between the other two cells, with at most one mark
from each. Thus if \(j\) counts the nearly flat incidences of \(F\),
\begin{equation}\label{eq:capacity}
              r\le k,\qquad b\le2j,\qquad r+b\le3k .
\end{equation}
If two directly charged edges of \(F\) are consecutive then \(F\)
itself has a nearly flat incidence between them. The other two
cells both mark at that vertex and round to right angles there.
The same directed-ray calculation applied to the two sources
gives error below \(2(.041)\). The shared ray in that calculation
is the interface between those sources, whether or not either
source marked that interface. Consequently \(j=0\) implies no
consecutive direct receipts, and \(r\ge3\) for a pentagon implies
\(j\ge1\).

We claim, cell by cell, that
\begin{equation}\label{eq:account}
       P_M(F)-m(k)+cs-c(r+b)
               \ge \zeta\,{\bf1}_{\{k\ne6,8\}} .
\end{equation}
We check all counts explicitly using \eqref{eq:budgets},
\eqref{eq:flat-table}, Lemma~\ref{lem:flat} and
\eqref{eq:long-table}.

\emph{Four graph edges.} If \(j\ge1\), then \(\sigma>.43\)
covers the deficit and even \(12c\). Otherwise \(b=0\).
For \(\sigma<.0085\) we have \(r=0\). If all sides are long,
then \(s=4\). Otherwise \(s\ge2\) and \(\sigma>.0025\).
Both \(4c\) and \(.0025+2c\) exceed \(.008443+\zeta\).
For \(.0085\le\sigma<.022\) no charge is received, and for
\(\sigma\ge.022\) we have \(.022>.008443+4c+\zeta\).

\emph{Five graph edges.} For \(j=1\), \(\sigma>.039\) covers
\(7c\) and the deficit. For \(j\ge2\), \(\sigma>.41\) covers
\(15c\) and the deficit. If \(j=0\), then \(r\le2\) and \(b=0\).
When \(\sigma<c\) the cell makes one mark and receives no charge.
For \(c\le\sigma<3c\) it still receives no charge.
For \(\sigma\ge3c\) it can pay \(2c\) and retain \(c\).
In all cases \(c-(m(5)-u_5)>\zeta\).

\emph{Six graph edges.} Here \(m(6)=u_6\).
For \(j\ge2\), \(\sigma>.084>18c\). If \(j=1\) and \(r\le3\),
Lemma~\ref{lem:flat} gives \(\sigma\ge.017>5c\).
For \(j\le1\) and \(r\ge4\), the four long edges give
\(\sigma>.064>8c\). If \(j=0\) and \(r=3\), three long edges
give \(\sigma>.020>3c\). Finally \(j=0,\ 1\le r\le2\) requires
\(\sigma\ge2c\) by \eqref{eq:transfer}. An uncharged six-edge
cell only uses \(P_M(F)\ge h\), so we can omit its excess.
Independently, if it has a subdivided side then
\(P_M(F)-h\ge u_5-h>18c+.03\). Even under the full charge
cap in \eqref{eq:capacity}, this leaves at least \(.03\).

\emph{Seven graph edges.} For \(j\ge3\), \(\sigma>.135>21c\).
For \(j\le2,\ r\ge2\), two long edges give
\(\sigma>.041>11c\). For \(r\le1\) and \(j=2\) we have
\(\sigma>.027>5c\), and for \(r\le1,\ j=1\) we have
\(\sigma\ge.017>3c\). In the remaining case \(j=0,\ r\le1\),
a direct charge requires a long edge, so \(\sigma\ge.00212\)
by Lemma~\ref{lem:long}. Since \(u_7-m(7)>.001131\), this
pays \(c\) with more than \(\zeta\) left. If \(r=0\) the same
positive difference suffices by itself.

\emph{Eight graph edges.} If \(j\ge3\), \(\sigma>.097>24c\).
When \(j\le2,\ r\ge1\), a long edge gives \(\sigma>.059>12c\).
When \(r=0\), one or two nearly flat incidences cost more than
\(.019\) or \(.048\), respectively, enough for \(2j\) charges.
Otherwise \(m(8)=u_8\) suffices.

\emph{Other graph-edge counts.} For \(k=3\) use
\(u_3\ge2\sqrt{3\sqrt3}>m(3)+9c+\zeta\). For \(k\ge9\),
\(u_k-m(k)=(k-8)\gamma>3kc+\zeta\), first at nine and
then by the slope comparison. This completes \eqref{eq:account}.

Every surviving mark creates exactly one charge, and the discarded
marks number at most \(8X+O(R)\). Summing \eqref{eq:account} and using
\(\sum_C m(k(C))=hN+2\gamma X+O(R)\) from Lemma~\ref{lem:euler}
proves \eqref{eq:sum} and both stated refinements.
\end{proof}

\begin{corollary}\label{cor:density}
For \(W=W_0\) let \(N_{\ne6}\) count cells of a patch with graph-edge
count other than six, and let \(D_6\) count the remaining cells with
a subdivided side. In the notation of Theorem~\ref{thm:sum},
\[
 \sum_C(P_M(C)-h)\ge
 \frac{2\zeta}{5}(N_{\ne6}+D_6)+(2\gamma-8c)X-O(R).
\]
If all graph-edge counts are five or seven then
\(\avp(\cT)\ge h+\zeta\). Along any sequence realizing
\(\avp(\cT)=h\), defects counted above have density zero,
and so do the cells with perimeter at least \(h+\tau\) for any
\(\tau>0\). In the doubly periodic equality case the tiling consists
of translates of a single centrally symmetric minimizing hexagon.
\end{corollary}
\begin{proof}
Euler's formula gives
\[
  2N_8\le3N_3+2N_4+N_5+O(R)\le3H+O(R),
\]
so \(N_{\ne6}=H+N_8\le(5/2)H+O(R)\). Use the \(D_6\) refinement
of Theorem~\ref{thm:sum} and \(.03>2\zeta/5\). For five--seven
tilings use \(H=N\). If the average tends to \(h\), both ratios
\((N_{\ne6}+D_6)/N\) and \(X/N\) tend to zero. Since
\(P_M(C)\ge0\), the total excess on six-edge cells is bounded
above by \(\sum_C(P_M(C)-h)+hN_{\ne6}\). This proves the
perimeter-density assertion.

In the doubly periodic equality case all vertices are trivalent,
all cells are six-sided without subdivisions, and each cell is a
minimizer, by the density assertions. Corollary~\ref{cor:flush}
shows that each minimizing hexagon has two right corners and four
\(135^\circ\) corners. At every vertex of the tiling exactly one
incident corner is right. Before common area-one normalization,
a side has length \(2t+(1-t)r\), where \(r\in\{0,1,2\}\) counts
its own right endpoints. Indeed, the contribution from either
endpoint is the tangent of half its exterior turn, equal to \(1\)
or \(t\). If the two incident cells agree on the side length,
they have the same \(r\); the number of right sectors bordering
the edge at its two ends is therefore \(2r\). At most one such
sector occurs at each end, so \(r\le1\). If \(r=1\), the right
end for one cell is the other end for its neighbor.

At an obtuse corner, exactly one bordering edge abuts the unique
right sector of another cell. Hence that edge has \(r=1\),
and the other has \(r=0\). Every obtuse corner has exactly one
right neighbor in its cell's cyclic list. It follows that the
corner pattern is right, obtuse, obtuse, right, obtuse, obtuse.
Equivalently the two omitted normals in the eight-point normal
grid are opposite, and each such cell is centrally symmetric.

To check orientation agreement, index supporting normals modulo
eight; each cell omits the pair \(j,j+4\). For a present normal
\(i\), its side has length \(2t\) if \(i-j\equiv2\pmod4\),
which fixes the omitted pair, and length \(1+t\) if
\(i-j\equiv\pm1\pmod4\). In the latter case the position of its
right endpoint distinguishes the two choices of sign. Across a
shared side the normal is reversed and the right endpoint is
reversed. Thus the opposite side of the same centrally symmetric
shape gives the unique matching orientation. Propagate this
agreement through the connected side-adjacency graph (a generic
path between two cell interiors avoids all vertices). This proves
the periodic conclusion. It does not assert that every isolated
minimizing six-gon is centrally symmetric, or exclude isolated
defects in a nonperiodic lower-mean equality case.
\end{proof}

\begin{theorem}\label{thm:main}
Let \(W_0\) be a regular octagon centered at the origin and
circumscribed about the Euclidean unit disk. Suppose an invertible
linear map \(L\) satisfies
\[
           (1-10^{-8})W_0\subset LW\subset(1+10^{-8})W_0 .
\]
Then \(\avp(\cT)\ge h(W)\) for every normal convex unit-area
tiling. In particular this holds when \(W\) is any nonsingular
linear image of \(W_0\).
\end{theorem}

Every isoperimetrix in this neighborhood still fails the weak
\(1/2\)-Dowker condition. Indeed, with \(\epsilon=10^{-8}\),
\[
 (u_5(LW)+u_7(LW))/2\le
 (1+\epsilon)(u_5(W_0)+u_7(W_0))/2
 <(1-\epsilon)h(W_0)\le u_6(LW).
\]
\begin{proof}[Proof of Theorem~\ref{thm:main}]
First suppose \((1-\epsilon)W_0\subset W'\subset(1+\epsilon)W_0\)
in the present coordinates, \(\epsilon=10^{-8}\).
Denote its perimeter and benchmark by \(P'\) and \(h'\).
For the same cells make the marks and charges using \(W_0\).
Call a cell counted if it has other than six graph edges or is
a charged six-edge cell. Every charged six-edge cell uses at
least one mark and the number of marks is at most \(4N_4+N_5\).
The bound on \(N_8\) in Corollary~\ref{cor:density} gives
\[
              \#\{\text{counted cells}\}
              \le H+N_8+4H\le(13/2)H+O(R).
\]
For the other cells \(P'\ge h'\) by \eqref{eq:cell} for \(W'\).
On each counted cell, support-function comparison and
\(h'\le(1+\epsilon)h\) give
\[
           P'-h'\ge(1-\epsilon)(P_M-h)-2\epsilon h .
\]
By the omission in Theorem~\ref{thm:sum}, summation gives
\[
 \sum_C(P'(C)-h')\ge
 \big((1-\epsilon)\zeta-13\epsilon h\big)H+
       (1-\epsilon)(2\gamma-8c)X-O(R).
\]
Both coefficients are positive. Division by \(N\) proves the
claim, also for the ellipse patches of Lemma~\ref{lem:euler}.

Finally let \(L\) be invertible and \(d=|\det L|\). Transform
unit-area cells to \(LC/\sqrt d\). Mixed-area covariance gives
\(\mathcal P_{LW}(LC/\sqrt d)=\sqrt d\,\mathcal P_W(C)\), and
\(h(LW)=\sqrt d\,h(W)\). The transformed patches are counted in
expanding ellipses, so the inequality transfers to the original
coordinates. Equality of the lower mean with the hexagonal
benchmark is attained for every \(W\) in the theorem by the
translative tiling from \eqref{eq:hex}.
\end{proof}

\begin{corollary}[Four--eight interfaces]\label{thm:oct}
For the exact octagonal isoperimetrix, if every cell has four
or eight graph edges, then \(\avp(\cT)\ge (u_4+u_8)/2+.0044>h\).
\end{corollary}
\begin{proof}
Write \(N_4,N_8\) for the corresponding cell counts in the patch,
and \(E_{ij}\) for the internal shared edges. The simple planar
adjacency graph of the eight-edge cells gives \(E_{88}\le3N_8\),
so \(E_{48}\ge2N_8-O(R)\). Each shared four--eight edge is
assigned to the quadrilateral if its length is at most \(41/50\),
and to the octagon otherwise. By Lemma~\ref{lem:length}, with
\(\eta=.0044\), each charged cell can pay \(\eta\) for every edge.
Thus the total perimeter is at least
\(4N_4+(u_8+2\eta)N_8-O(R)\). Euler's bound gives
\(N_8\le (N_4+N_8)/2+O(R)\) and \(u_8+2\eta<4\).
Dividing proves the claim; the excess over \(h\) exceeds
\(.0001788\).
\end{proof}

\section{Common estimates for the decagon and tetradecagon}

Let \(V_m\) be the regular \(m\)-gon circumscribed about the
Euclidean unit disk. The case \(m=8\) was resolved above. The
first-moment side-count test also fails for \(m=10,14\)
\cite[Theorem~3.2]{LW}. We first isolate the local estimates
needed in both proofs. All lengths are measured in the coordinates
of the indicated perturbation.

For \(m=10\) put \(b_0=10\), and for \(m=14\) put \(b_0=7\).
Define
\[
 c_m=\frac{u_6-u_{b_0}}{b_0-6},\qquad
 \ell_m(k)=u_6-c_m(k-6),\qquad \Delta=7/4000.
\]
Write \(s(F)=P_M(F)-\ell_m(k(F))\) for the reserve of a cell.
A negative reserve is a deficit.

\begin{lemma}[Baseline reserves and a long-edge estimate]\label{lem:baseline}
Suppose \((1-10^{-6})V_m\subset W\subset(1+10^{-6})V_m\) for
\(m=10\) or \(14\). Then \(c_m>.04\), and only a genuine pentagon
with five graph edges can have a deficit, necessarily less than
\(\Delta\). The reserves at graph counts three and four exceed
\(3\Delta\) and \(4\Delta\), respectively.
For \(m=14\), every cell of graph count \(k\ge8\) has reserve
greater than \(k\Delta\), and a seven-edge cell with a graph edge
of Euclidean length at least \(19/25\) has reserve greater than
\(7\Delta\).
\end{lemma}
\begin{proof}
We use the regular polygon formula of
\cite[Lemma~3.2]{LW}: if \(m=kq+r\), \(0\le r<k\), for \(4\le k\le m\),
\begin{equation}\label{eq:regular-profile}
 A_k(V_m)=(k-r)\tan(q\pi/m)+r\tan((q+1)\pi/m).
\end{equation}
For \(k\ge m\) this area equals \(|V_m|\). For the perturbation,
each \(u_k\) lies in the interval with endpoints
\((1-10^{-6})u_k(V_m)\) and \((1+10^{-6})u_k(V_m)\).
For triangles we can instead use the Euclidean disk inside
\((1-10^{-6})V_m\).
The interval comparisons are
\begin{equation}\label{eq:dec-tetra-certified}
\begin{gathered}
 c_m>.04,\quad u_3-\ell_m(3)>3\Delta,\quad u_4-\ell_m(4)>4\Delta,\\
 \ell_m(5)-u_5<\Delta,\qquad u_k\ge\ell_m(k)\quad(k\ge6).
\end{gathered}
\end{equation}
For \(m=14\) we also have \(u_k-\ell_m(k)>k\Delta\) for \(k\ge8\).
The checks for the last inequalities need only go up to \(m+1\):
for larger \(k\), use \(u_k\ge2\sqrt{|W|}\) and the decreasing
comparison line, whose slope in absolute value exceeds \(\Delta\).
At \(k=6,b_0\) the comparison is an identity.
They follow by substitution in the regular polygon area formula.
For example, the deficit at five is less than \(0.001144\) for
\(m=10\), and less than \(0.001724\) for \(m=14\).

A five-edge cell with at most four genuine sides uses the stronger
bound \(u_4>\ell_m(5)\), from the same formulas. Thus only genuine
pentagons of graph count five can have deficits.

A seven-edge cell with a graph edge of length at least \(L=19/25\)
has a genuine side of length
\(l\ge L\). Upon adding an outward isosceles triangle on
this side with height \(l\tan(\pi/8)/2\), the convex hull has
at most eight sides. Its area is at least \(1+l^2\tan(\pi/8)/4\),
and its Euclidean perimeter is increased by at most
\(l(\sec(\pi/8)-1)\). This is the same convex-hull argument
used in Lemma~\ref{lem:length}. The Euclidean polygonal
isoperimetric inequality gives, with \(t=\tan(\pi/8)\),
\[
 \per(C)\ge\Phi(l)
 =2\sqrt{8t}\sqrt{1+tl^2/4}-(\sqrt{1+t^2}-1)l.
\]
The function is convex and \(\Phi'(L)>0\).
Since \(W\supset (1-10^{-6})D\), its reserve is at least
\[
 (1-10^{-6})\Phi(L)-u_7(W)>7\Delta
\]
above \(\ell_{14}(7)=u_7(W)\).
\end{proof}

The following accounting observation will be used twice. If a
constant \(d>0\) bounds all pentagonal deficits, with \(2c_m>4d\),
it suffices to assign each entirely trivalent deficit pentagon one
charge of size \(d\) to cells whose nonnegative reserves cover
their total receipts. We omit \(O(R)\) sources near the boundary
so that all payers lie in the patch. The remaining uncharged
deficit pentagons meet vertices of degree at least four, and
number at most \(4X\), since \(j\le4(j-3)\) for \(j\ge4\).
Lemma~\ref{lem:euler} then gives
\begin{equation}\label{eq:common-account}
 \sum_{F\in\mathcal F_R}P_M(F)
 \ge N_R u_6+(2c_m-4d)X-O(R).
\end{equation}
This proves the sharp mean inequality, since \(N_R\) is quadratic
in \(R\); the minimizing translative hexagonal tiling attains it.
The useful conditional variants of this observation are recorded
in Appendix~\ref{app:conditional}.

\subsection{Finite support tests for the two remaining regular norms}

\begin{lemma}[Finite support minimization]\label{lem:finite-support}
Let \(V\) be a regular polygon of unit inradius and \(k\ge5\).
Consider its enclosures given by \(k\) supporting half-planes, with
specified cyclic order, some labeled normal angles constrained to
closed intervals, and the rest free. Fixed angles are allowed as
one-point intervals. Write \(A_{k-1}=A_{k-1}(V)\). If one such
enclosure has area at most \(M\), and
\[
 M<\min\left\{A_{k-1},\,2+(k-2)\tan\!\left(\frac{\pi}{2(k-2)}\right)\right\},
\]
a minimum occurs with every free normal on the facet grid and
every constrained normal on the grid or at an endpoint of its
interval. The cyclic order, in particular any required
consecutiveness, is retained.
\end{lemma}
\begin{proof}
The compactness argument after \eqref{eq:rotate} applies to
the specified closed angle intervals and cyclic order. The area
cap \(M<A_{k-1}\) excludes coincident or redundant lines in the
minimizer, so the cyclic order is preserved under small rotations.

If two adjacent gaps have sum \(s\ge\pi\), the enclosure of the
unit disk in these normals has area at least
\[
   2\tan(s/4)+(k-2)\tan\!\left(\frac{2\pi-s}{2(k-2)}\right).
\]
This follows by Jensen on the two gaps and the remaining gaps
separately. The right side is nondecreasing for \(\pi\le s<2\pi\),
since \(s/4\ge(2\pi-s)/(2(k-2))\). At \(s=\pi\) it already
exceeds \(M\). Consequently the outer span of the adjacent normals
across each individual normal is smaller than \(\pi\).

An off-grid support touches a vertex of \(V\).
If it is free or lies in the interior of its allowed interval,
it can be rotated slightly through that vertex in either
direction, with all side lengths still positive. At a minimum
the linear term of \eqref{eq:rotate} forces the two distances
from the contact to the endpoints to agree. They are then
positive, and the quadratic term is strictly negative since
the two turns have sum less than \(\pi\), by the same rotation
identity. This contradicts minimality. Only the stated grid or
endpoint directions remain.
\end{proof}

\subsection{Convex allocation of the angular gaps}

The preceding normal reduction can be used without enumerating
subsets of the facet grid. We give an elementary allocation rule
that will also handle two prescribed normals in the tetradecagon.

For a regular \(m\)-gon of unit inradius put
\(q=2\pi/m\), \(h(e)=\cos e+\tan(q/2)\sin|e|\) for
\(|e|\le q/2\). If two successive supporting lines have
supports \(p,p'\) and normal gap \(g\in(0,\pi)\), their
joint contribution to the area is
\begin{equation}\label{eq:dec-pair-area}
 C(p,p',g)=\frac{2pp'-(p^2+(p')^2)\cos g}{2\sin g}.
\end{equation}
This follows by summing the two half-side contributions in the
support-times-length formula. In particular
\(C(1,1,g)=\tan(g/2)\).
For a gap between a grid normal and a prescribed normal,
\[
 C(1,h,g)=\frac{(h+1)^2}{4}\tan(g/2)
          -\frac{(h-1)^2}{4}\cot(g/2).
\]

\begin{lemma}[Discrete convexity of the gap costs]\label{lem:gap-cost}
If one endpoint of a gap is prescribed and the other moves along
the facet grid, the successive area contributions form a convex
sequence on the admissible positive gaps less than \(\pi\).
The same is true for gaps between grid normals.
Consequently, a prescribed sum of integral grid-step counts is
minimized by taking the smallest available marginal increases.
\end{lemma}
\begin{proof}
Put \(d=q/2\) and \(x=g/2\). If the prescribed normal has
error of magnitude \(e\in(0,d]\), then
\[
 \frac{h(e)-1}{h(e)+1}
      =\tan(e/2)\tan(d-e/2).
\]
The least positive gap in either direction is \(e\) or \(q-e\).
Thus, for \(x\) corresponding to any admissible gap,
\[
 \left(\frac{h(e)-1}{h(e)+1}\right)^2
 \le \tan x\,\tan^2(x+d)\,\tan(x+2d)
\]
whenever the three successive gaps are admissible.
Subtracting the two consecutive increments of \(\tan x\) gives
\[
 \tan(x+2d)-2\tan(x+d)+\tan x
   =\frac{2\sin^2d\,\sin(x+d)}
          {\cos x\cos(x+d)\cos(x+2d)}.
\]
The corresponding second difference of \(-\cot x\) is
\[
 -\frac{2\sin^2d\,\cos(x+d)}
        {\sin x\sin(x+d)\sin(x+2d)}.
\]
The displayed ratio inequality proves convexity of \(C\).
When \(e=0\), this is just convexity of tangent.
Finally, for convex sequences \(f_i\) on consecutive integers,
a feasible allocation \((j_i)\) of a fixed sum minimizes
\(\sum_i f_i(j_i)\) if a common number \(\lambda\) satisfies
\begin{equation}\label{eq:allocation-lambda}
 f_i(j_i)-f_i(j_i-1)\le\lambda
       \le f_i(j_i+1)-f_i(j_i)
\end{equation}
for each existing predecessor and successor.
Indeed each \(j_i\) then minimizes \(f_i(j)-\lambda j\), and
the linear terms cancel on summation. This is equivalent to taking
the smallest increments, and proves the assertion.
\end{proof}

Define
\[
 G_j=\tan(jq/2),\quad
 L_a(e)=C(1,h(e),aq+e),\quad
 R_b(e)=C(h(e),1,bq-e).
\]
For a single prescribed normal \(0<e\le q/2\), its grid neighbors
are \(-aq\) and \(bq\), where \(a,b\) are integers. The gap bounds
are
\[
 0\le a\le m/2-1,\qquad 1\le b\le m/2,\qquad
 1\le j_i\le m/2-1 \quad (1\le i\le k-2)
\]
for the even \(m\) considered here. The other \(k-2\) gaps are
\(j_iq\) and \(a+b+\sum_i j_i=m\). Convexity balances these
ordinary gaps: if \(m-a-b=(k-2)s+r\), \(0\le r<k-2\), the
minimum cost for them is \((k-2-r)G_s+rG_{s+1}\).
In particular the least area allowed by the allocation \((a,b)\) is
\begin{equation}\label{eq:single-allocation}
 L_a(e)+R_b(e)+(k-2-r)G_s+rG_{s+1}.
\end{equation}
Minimizing over these integer ranges, without requiring that
every line remain a genuine side, is a relaxation of the geometric
problem. Therefore even the relaxed minimum is a valid lower
bound. At the endpoint angles in \eqref{eq:allocation-table}, the minimizing
pairs \((a,b)\) are \((2,2),(1,2),(1,1)\)
for \(m=10\) and \(k=5,6\text{--}9,10\), respectively,
and \((2,3)\) for \(m=14,k=5,6\).
The marginal choices and positive slacks in that table verify
\eqref{eq:allocation-lambda}. 
For example, take \(m=14,k=6,e=.041\). The allocation uses
\(a=2,b=3\) and ordinary steps \(2,2,2,3\).
For \(\lambda=G_3-G_2\), the outward bounds (Appendix~\ref{app:cert})
give
\[
 \begin{split}
 L_2-L_1&<.259400<.315898<\lambda
                 <.315899<.327271<L_3-L_2,\\
 R_3-R_2&<.310551<.315898<\lambda
                 <.315899<.441816<R_4-R_3.
 \end{split}
\]
Every ordinary step 2 or 3 minimizes \(G_j-\lambda j\)
by convexity (the increment from 2 to 3 is exactly \(\lambda\)).
This checks \eqref{eq:allocation-lambda} and hence the global
minimum under the sum constraint, rather than one particular
configuration. The other rows work in the same way.

\subsection{An angular majorization bound}

We will also use a single convexity argument to exclude
unbalanced rounded turn lists. For \(\delta>0\), if the normal
errors are at most \(\delta\) and a rounded turn has \(j\) steps,
its true turn belongs to
\[
 I_j=[\max(0,jq-2\delta),jq+2\delta]\cap[0,\pi).
\]
Put \(f(\theta)=\tan(\theta/2)\). For a trial level \(z\) with
\(0<z<\pi\), set \(\lambda=f'(z)=\tfrac12\sec^2(z/2)\).
The function
\[
 \psi(j)=\min_{\theta\in I_j}
                \{f(\theta)-\lambda\theta\}
\]
is convex as a function of the real variable \(j\):
the feasible set \(|\theta-jq|\le2\delta\), \(0\le\theta<\pi\)
is convex, and partial minimization preserves convexity.
The minimum is found simply by clipping \(z\) to \(I_j\).
Thus, for a rounded list \(v=(j_1,\ldots,j_k)\) of sum \(m\),
the disk-tangent area is bounded below by
\begin{equation}\label{eq:majorization}
 \mathcal B_\delta(v;z)=2\pi\lambda+\sum_{i=1}^k\psi(j_i).
\end{equation}
By convexity this bound can only decrease when two unequal
integer steps are moved closer together at fixed sum. Equivalently,
it is monotone under majorization. In the applications below
we need only the least unbalanced lists; the geometry of the
list, not the number of its permutations, gives the bound.

\section{The decagonal case}\label{sec:decagon-full}
Let \(V=V_{10}\) denote the regular decagon of unit inradius and
put \(q=\pi/5\). For any centrally symmetric convex disk \(B\), write
\[
 u_k(B)=2\sqrt{A_k(B)},\qquad
 c_B=\frac{u_6(B)-u_{10}(B)}4,\qquad
 \ell_B(k)=u_6(B)-(k-6)c_B .
\]
Here \(P_B\) denotes the anisotropic perimeter with support function
\(h_B\) in the outward side normals. In particular \(P_M=P_W\) when
\(W\) is the isoperimetrix of the norm in question.

\begin{theorem}\label{thm:decagon-full}
Suppose \(W\) is centrally symmetric and
\[
 (1-10^{-6})V_{10}\subset W\subset (1+10^{-6})V_{10}.
\]
Then every normal convex unit-area tiling satisfies the sharp
mean-perimeter bound \(u_6(W)\).
\end{theorem}

\subsection{Comparison reserves and a finite support test}
Write \(\epsilon=10^{-6}\), \(d=3/2500\) and define the reserve of a
tile \(F\) to be \(P_W(F)-\ell_W(k(F))\), where \(k(F)\) is its graph-edge
count. Use the regular area profile \eqref{eq:regular-profile}
with \(m=10\) and \(A_k(V)=|V|\) for \(k\ge10\).
The sandwich gives
\((1-\epsilon)u_k(V)\le u_k(W)\le(1+\epsilon)u_k(V)\).
The polygonal isoperimetric estimate, the area profile and the
inscribed-disk estimate for \(k=3\) give the following bounds:
\begin{center}
\begin{tabular}{@{}ll@{}}
\toprule
Test & Strict bound where an inequality is indicated\\
\midrule
\(c_W\) & \(>0.04159\)\\
\(\ell_W(5)-u_5(W)\) & \(<0.001144<d\)\\
\(u_k(W)-\ell_W(k)\), \(k=6,10\) & \(=0\)\\
\(u_k(W)-\ell_W(k)\), \(k=7,8,9\) & \(>0.000688,\ 0.000930,\ 0.000704\), respectively\\
Reserve for \(k=3,4\) & \(>2d\)\\
\(u_{k-1}(W)-\ell_W(k)\), \(5\le k\le10\) & \(>2d\)\\
\(u_{10}(W)-2\sqrt{|W|}\) & \(<0.000008\)\\
\bottomrule
\end{tabular}
\end{center}
The last bound and the slope \(c_W\) also give reserve \(>2d\)
for \(k\ge11\).
Thus negative reserves are confined to genuine pentagons with five
graph edges, and their deficits are less than \(d\).
Call a tile \emph{low} if its reserve is less than \(2d\).
A low tile has \(5\le k\le10\) with all \(k\) sides genuine.

For use below, the support function of \(V\) in a direction with
signed error \(e\) from a nearest facet normal is
\[
 h(e)=\cos e+\tan(q/2)\sin|e|,\qquad |e|\le q/2.
\]
We give the finite test used to control these errors. Suppose a
unit-area genuine \(k\)-gon satisfies \(P_V\le T\), and set
\(M_T=(T/2)^2\). Its supporting enclosure for \(V\) has area at
most \(M_T\). For the thresholds below, we have
\[
 A_{k-1}(V)>M_T,\qquad
 2+(k-2)\tan\!\left(\frac{\pi}{2(k-2)}\right)>M_T .
 \tag{D1}\label{eq:dec-compact-thresholds}
\]
If an offending normal has error at least \(E>0\), use a symmetry
of \(V\) to put its angle in \([E,q/2]\) relative to a fixed grid
normal. Lemma~\ref{lem:finite-support}, with the two thresholds
\eqref{eq:dec-compact-thresholds}, reduces the minimal-area
enclosure with that constraint to \(e=E,q/2\), with all other
normals on the grid.

The allocation formula \eqref{eq:single-allocation} now gives the
minimum with one normal prescribed. Thus the comparison with the
area cap \(M_T\) needs only two evaluations, at \(e=E,q/2\), for
each perimeter threshold; all remaining gaps were minimized by
convexity in Lemma~\ref{lem:gap-cost}.

\subsection{Sources and low neighbors}
A genuine pentagon of negative reserve is a \emph{source}.
For such a pentagon \(P_V<T_0:=3.813080\). To check this with the
correct perturbation sign, note that
\[
 \ell_W(5)=\frac{5u_6(W)-u_{10}(W)}4
 \le (1+\epsilon)\ell_V(5)+\frac{\epsilon u_{10}(V)}2,
 \qquad (1-\epsilon)P_V\le P_W.
 \tag{D4}\label{eq:dec-five-sandwich}
\]
For a low receiver take
\[
 T_k=\frac{(1+\epsilon)\bigl(\ell_V(k)+2d\bigr)}{1-\epsilon}
             +0.000002\,\mathbf{1}_{\{k=5\}}.
 \tag{D5}\label{eq:dec-receiver-threshold}
\]
The term at \(k=5\) covers the correction in
\eqref{eq:dec-five-sandwich}; at \(k\ge6\) the coefficients in
\(\ell_W(k)\) are nonnegative for \(k\le10\).
The lower bounds on \eqref{eq:single-allocation} minus \(M_T\)
in \eqref{eq:dec-normal-table} are all positive.
Thus source errors are less than \(.005\) and low-tile errors
less than \(.04\).
All finite decimals used as bounds are rational; the short numerical estimates follow by the elementary bounds in Appendix~\ref{app:cert}.

For a true turn \(\theta\) at one vertex of a genuine \(k\)-gon, the
unit-disk tangent area is bounded below by
\[
 J_k(\theta)=\tan(\theta/2)+(k-1)
                   \tan\!\left(\frac{2\pi-\theta}{2(k-1)}\right).
\]
The function decreases up to \(2\pi/k\) and increases thereafter.
The source has rounded turn steps all equal to \(2\): a different
step gives a turn at most \(q+0.01\) or at least \(3q-0.01\).
At these respective endpoints \(J_5\) exceeds \(M_{T_0}\) by
\(0.1032\) and \(0.1851\), respectively.

Every source edge has Euclidean length greater than \(0.726\).
To see this, fix a source side in its supporting enclosure and write
\(E_0=0.005\). At either end its half-length has the form
\((p'-p\cos\alpha)/\sin\alpha\), where \(p\) is the fixed support,
\(p'\) the neighboring support and \(\alpha\) the true turn.
It increases with the error of the neighboring normal in the
direction that enlarges \(\alpha\): the derivative after
multiplication by \(\sin^2\alpha\) is bounded below by
\[
 1-h(E_0)\cos(2q-2E_0)-\tan(q/2)>0 .
\]
We can therefore bound both halves from below by taking the extreme
neighboring errors that shrink the turns. Their support values
are then \(h(E_0)\ge p\) and their turns sum to \(4q-2E_0\).
Jensen's inequality gives total supporting-side length at least
\(L=2h(E_0)\tan((2q-E_0)/2)\). The half-sum of the cotangents
of the true turns is at most
\(
 K=\bigl(\cot(2q-2E_0)+\cot(2q)\bigr)/2
\):
first take the same extreme neighboring errors, since cotangent
decreases, and then use its convexity at fixed sum as the middle
normal varies. All turns at the chosen side are acute; moving
its line outward by \(x=0.067\) increases the two adjacent side
lengths, and \(L-2Kx>0\) ensures the moved side stays positive.
By \eqref{eq:shift} and mixed area, the true length \(l\) satisfies
\[
 l\ge\frac{2\sqrt{A_5(V)+Lx-Kx^2}-T_0}{x}>0.72605 .
 \tag{D6}\label{eq:dec-source-long}
\]

The low tiles have only rounded steps \(1,2\). A step at least \(3\)
would give a true turn at least \(3q-0.08\);
\(J_k(3q-0.08)>M_{T_k}+0.1079\) for all six \(k\).
To exclude a zero step, note that the rounded list sums to ten.
If \(k=5\) this is impossible with every step at most two.
For \(6\le k\le10\), any list with a zero majorizes the list
having one zero and the remaining \(k-1\) steps as equal as
possible. Apply \eqref{eq:majorization} with \(\delta=.04\)
to these five lists. The rational trial levels and lower bounds
for \(\mathcal B_{.04}-M_{T_k}\) are
\[
\begin{array}{c|ccccc}
 k&6&7&8&9&10\\ \hline
 z&1.241&1.197&.668&.642&.628\\
 \text{lower bound}&.0514&.0237&.0247&.0391&.0529
\end{array}
\]
Every bound is positive, as desired.

A low tile sharing a source edge has step \(2\) at both ends of the
edge. Otherwise the unordered endpoint steps are \((1,1)\) or
\((1,2)\). The shared normal is within \(0.005\) of the grid
(the opposite normal has the same error). Its true endpoint
turn for step \(g\) is in \([gq-0.045,gq+0.045]\). The original
supporting-side length and the cotangent half-sum are bounded above
by
\[
 L'=\sum_{g}\frac{h(0.04)-\cos(gq+0.045)}{\sin(gq+0.045)},\qquad
 K'=\frac12\sum_g\cot(gq-0.045).
\]
Here \(p\ge1,\ p'\le h(.04)\), and
\((h(.04)-\cos\alpha)/\sin\alpha\) is increasing on the indicated
turn ranges, all acute. Apply the inward displacement
bound \eqref{eq:reverse} for the isoperimetrix \(V\) with
\(y=.075\):
\[
 l\le\frac{T_k-2\sqrt{A_k(V)-L'y-K'y^2}}{y}<.71071
 \tag{D8}\label{eq:dec-receiver-short}
\]
for each of the two step pairs and \(5\le k\le10\), contrary to
\eqref{eq:dec-source-long}.

\subsection{Simultaneous payment}
We now prove Theorem~\ref{thm:decagon-full}. For each source whose
vertices are all trivalent, the five opposite neighbors are distinct
because convex intersections are connected and the source sides have
no graph subdivisions. Two consecutive neighbors cannot both be
low: at their common vertex with the source, all three tile turns
would have rounded step \(2\). Their true sum differs from \(6q\)
by at most \(0.01+2(0.045)<q\), whereas at any trivalent vertex
the three turns sum to \(\pi=5q\).
Thus each source has at least three opposite neighbors of reserve
at least \(2d\).

Take the finite sources far enough inside the disk patch that all
their opposite neighbors are in the patch. The adjacency graph
between these sources and neighbors of reserve at least \(2d\)
is simple, bipartite and planar: draw edges between interior tile
points through the relative interiors of the shared edges. A source
cannot itself be a high-reserve receiver. For any finite source
subset \(U\), the graph induced by \(U\) and its receiver set
\(N(U)\) has at least \(3|U|\) edges and at most
\(2(|U|+|N(U)|)\) edges. Consequently \(|U|\le2|N(U)|\);
Hall's theorem, with two copies of each receiver, assigns each
source to one receiver and each receiver to at most two sources.
Transfer one charge \(d\) for each assignment. This covers each source deficit without charging any receiver beyond its reserve.

Each source omitted from the matching either meets a higher-degree
vertex or lies in the boundary strip. Since \(2c_W>4d\), the common
accounting estimate \eqref{eq:common-account} finishes the proof.

\section{The tetradecagonal case}\label{sec:tetradec-full}
Throughout this section put \(W=V_{14}\), \(q=\pi/7\),
\(t_i=\tan(iq/2)\), \(d=7/4000\), and \(\ell=\ell_{14}\).
The support at error \(e\) is \(h(e)=\cos e+t_1\sin|e|\)
for \(|e|\le q/2\), and the reserve is \(s(F)=P_M(F)-\ell(k(F))\).
The regular area profile gives the following direction-free bounds.

\begin{lemma}\label{thm:tetragrid}
Every graph count \(k=3,4\) or \(k\ge8\) has reserve greater
than \(3kd\). The same holds for \(k=5,6,7\) if the boundary
has a subdivision. The only possible negative reserve is
that of a genuine pentagon; its deficit is less than \(d\).
An unsubdivided heptagon sharing an edge of length at least
\(19/25\) has reserve greater than \(7d\).
\end{lemma}
\begin{proof}
For the first assertion substitute the area profile into
\(u_k-\ell(k)>3kd\), with the inscribed-disk estimate at three.
It suffices to check through fourteen; the slope of \(\ell\)
in absolute value exceeds \(3d\), while \(u_k=u_{14}\)
after fourteen. A subdivision allows the stronger bound
\(u_{k-1}\), giving the three further comparisons.
The uncharged deficits are bounded in Lemma~\ref{lem:baseline}, and its heptagon
long-side estimate gives the last assertion.
\end{proof}

\subsection{Angular bounds and an individual transfer}
The following local result handles one mark at a time;
Theorem~\ref{thm:tetradec-full} establishes simultaneous assignment.

\begin{proposition}\label{prop:tetra-single}
Each entirely trivalent deficit pentagon has three candidate
sides of length greater than \(0.78\), whose two exterior turns
exceed \(3q-0.082\). For each candidate there is a tile with
reserve at least \(d\), either across the side or at one of its
endpoints, distinct from the marking pentagon.
The corresponding sufficient condition with distinct paying tiles
is recorded in Appendix~\ref{app:conditional}.
\end{proposition}
\begin{proof}
We first show that for perimeter bounds \(\ell(5),\ell(5)+d,u_6+d\)
on a source pentagon, receiving pentagon, and receiving hexagon,
respectively, all normal errors are less than \(.041,.100,.041\)
and the rounded step lists are balanced.

For a perimeter bound \(B\), the supporting enclosure has area at most
\(M_B=(B/2)^2\). Direct substitution gives
\[
 A_{k-1}>M_B,\qquad
 2+(k-2)\tan\!\left(\frac{\pi}{2(k-2)}\right)>M_B .
\]
Normalize an offending normal to \([\delta,q/2]\). By
Lemma~\ref{lem:finite-support}, only the endpoints with
all other normals on the grid need be considered.
The four caps and strict lower area bounds from
\eqref{eq:single-allocation} are in \eqref{eq:tetra-normal-table}
(the cap column is rounded up). The last row is used in
the two-mark argument.
Thus the normal errors are bounded as asserted.

A step at least seven gives disk-tangent area at least
\(\cot\delta\), which exceeds the cap.
A nonbalanced five-step list of sum fourteen must contain
a step at least four, and therefore majorizes
\((2,2,3,3,4)\).
A nonbalanced six-step list either contains a step at least
four and majorizes \((2,2,2,2,2,4)\), or has a step at most
one and majorizes \((1,2,2,3,3,3)\).
In each case balance the remaining entries after fixing the
extreme entry; moving the extreme closer to the mean can
only decrease majorization.
By \eqref{eq:majorization} it suffices to check these three
patterns. The last row below will be used later; among
six-step lists with at least four entries at most two,
any nonbalanced list has a step at least four.
\begin{center}
\begin{tabular}{@{}lrrr@{}}
\toprule
Least unbalanced list & \(\delta\)&\(z\)& lower bound on
\(\mathcal B_\delta-M_B\)\\
\midrule
\((2,2,3,3,4)\)&.041&1.305&.0740\\
\((2,2,3,3,4)\)&.100&1.246&.0070\\
\((1,2,2,3,3,3)\)&.041&1.264&.0110\\
\((2,2,2,2,2,4)\)&.041&.914&.0876\\
\((2,2,2,2,2,4)\)&.100&.938&.0291\\
\bottomrule
\end{tabular}
\end{center}
This proves the balanced step assertions without listing
individual rounded patterns.

\smallskip\noindent\emph{Length of the candidate sides.}
Let \(E<.041\) be the largest absolute angular error of a
source. If \(E>0\), use a symmetry and minimize the area subject
to a prescribed normal in \([E,q/2]\). Lemma~\ref{lem:finite-support}
reduces a minimum within the source cap to a list with the
prescribed normal at \(E\) or \(q/2\) and all free normals on the
grid. The latter is impossible by the first row of
\eqref{eq:tetra-normal-table}.
Fix one such minimizing grid list at error \(E\), and write
\(A(e)\) for its area when only the prescribed normal moves, for
\(0\le e\le .041\). The auxiliary area of the actual source is
at least \(A(E)\), because its own normal list was feasible in
the constrained minimization. A nominal gap of at least four
steps in the minimizing list would have size at least \(4q-.041\)
and \(J_5(4q-.041)>3.7445\), above the area cap \(3.67475\).
In particular both gaps \(\alpha(e),\beta(e)\) adjoining the
moving normal stay acute throughout \(0<e\le .041\).

Here is a direct proof of concavity of \(A\). Remove the prescribed
line, and let \(O\) be the vertex of the fixed enclosure formed
by the two adjacent grid supports. Their outer span is less than
\(\pi\), so the remaining polygon is bounded. The moving support
passes through a fixed vertex \(P\) of \(V_{14}\) for all these errors.
The two adjacent grid supports cannot be consecutive facets of
\(V_{14}\): then the moving line would have been redundant at \(E\).
Consequently \(O\) lies strictly outside the moving support for
\(e>0\). Each intersection with a neighboring line lies between
\(O\) and a point of its facet in \(V_{14}\). Thus the cut removes
exactly the triangle \(OAB\) at the tip, with the same two adjoining
lines throughout the interval, as in Figure~\ref{fig:wedge}.
Write \(P-O=u\mathbf a+v\mathbf b\), where \(\mathbf a,\mathbf b\)
are the two unit ray vectors and \(u,v\ge0\).
The angles of \(OAB\) at \(A,B\) are \(\alpha,\beta\), respectively.
The sine rule gives \(OA/OB=\sin\beta/\sin\alpha\); since
\(u/OA+v/OB=1\),
\[
 OA=u+v\frac{\sin\beta}{\sin\alpha},\qquad
 OB=v+u\frac{\sin\alpha}{\sin\beta}.
\]
The product \(OA\cdot OB\) is a constant plus nonnegative
multiples of \(\cot\alpha\) and \(\cot\beta\), because the span
\(\alpha+\beta\) is fixed. Cotangent is convex for acute angles,
so the removed area is convex in \(e\), and \(A(e)\) is concave.
Continuity handles a coincident support at \(e=0\).

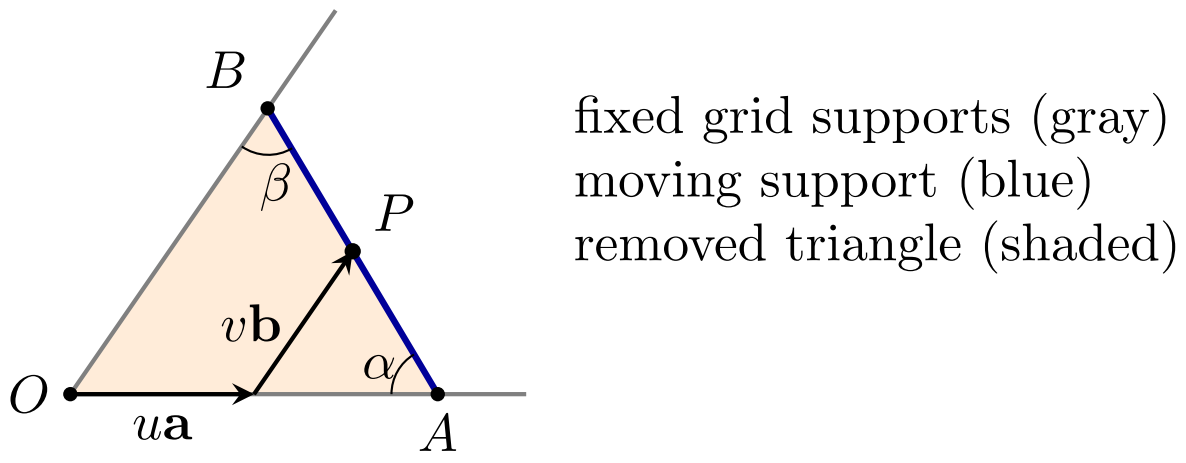
\begin{figure}[htbp]
\centering
\begin{tikzpicture}[scale=.90,>=stealth,font=\small]
\coordinate (O) at (0,0);
\coordinate (A) at (2.7,0);
\coordinate (B) at (1.45,2.1);
\coordinate (U) at (1.35,0);
\coordinate (P) at ($(U)+(.725,1.05)$);
\fill[orange!15] (O)--(A)--(B)--cycle;
\draw[gray,thick] (O)--(3.35,0);
\draw[gray,thick] (O)--(1.95,2.82);
\draw[blue!60!black,very thick] (A)--(B);
\draw[dashed] (U)--(P);
\draw[->,thick] (O)--(U) node[midway,below] {\(u\mathbf a\)};
\draw[->,thick] (U)--(P) node[midway,left] {\(v\mathbf b\)};
\fill (O) circle (1.5pt) node[left] {\(O\)};
\fill (A) circle (1.5pt) node[below] {\(A\)};
\fill (B) circle (1.5pt) node[above left] {\(B\)};
\fill (P) circle (1.7pt) node[above right] {\(P\)};
\draw (A)+(-.34,0) arc[start angle=180,end angle=121,radius=.34];
\node at (2.27,.20) {\(\alpha\)};
\draw (B)+(-.19,-.28) arc[start angle=235,end angle=301,radius=.34];
\node at (1.51,1.52) {\(\beta\)};
\node at (3.55,1.55) [align=left,anchor=west] {fixed grid supports (gray)\\moving support (blue)\\removed triangle (shaded)};
\end{tikzpicture}
\caption{Cutting a fixed wedge at the support through \(P\).
The orange triangle has fixed angle at \(O\); its two intercepts
depend on the turning angles \(\alpha,\beta\).}
\label{fig:wedge}
\end{figure}

Call the three source sides flanked by steps \(3,3\) candidates;
their true exterior turns exceed \(3q-.082\).
From the perpendicular foot on the auxiliary side to either
endpoint the length is \((p'-p\cos\alpha)/\sin\alpha\), with
\(p,p'\) the adjacent supports and \(\alpha\) the true turn. Its derivative in the
neighboring error direction that increases \(\alpha\) is positive:
after multiplication by \(\sin^2\alpha\), it is at least
\(1-h(.041)\cos(3q-.082)-t_1>0\). Thus the minimum occurs when
both neighboring errors shrink the turns as much as possible.
Their supports become \(h(E)\ge p\) and their turns sum to
\(6q-2E\). Jensen gives auxiliary side length at least
\(L(E)=2h(E)\tan((3q-E)/2)\); monotonicity and convexity of
cotangent give its cotangent half-sum at most
\(K(E)=[\cot(3q-2E)+\cot(3q)]/2\).
The function \(K\) is convex; \(L\) is concave, because with
\(z=\tan((3q-e)/2)<1\),
\[
 L''(e)/2=h(e)z(z^2-1)/2-h'(e)(1+z^2)<0 .
\]
Here \(h'(e)>0\) on this interval. Since \(L(0)>L(.041)\)
and \(K\) is increasing, for \(x=.09\) the displaced side stays
positive: \(L(E)-2xK(E)\ge L(.041)-2xK(.041)>1.49\).
The adjacent sides increase because the turns are acute.
Equations \eqref{eq:shift} and \eqref{eq:quadratic}, applied to
the actual source's enclosure of area at least \(A(E)\), now
bound its side length from below by
\[
  \frac{2\sqrt{A(E)+xL(E)-x^2K(E)}-\ell(5)}x .
\]
The radicand is concave, so its minimum over \([0,.041]\)
occurs at an endpoint. There \(A(0)\ge A_5\) and
\(A(.041)>3.674766\) by the single-normal bound. Substitution
gives lengths greater than \(.7949\) and \(.7845\), respectively.
The smaller bound applies also to the intermediate errors. If \(E=0\)
we use the first endpoint directly. All three candidate sides
therefore have length greater than \(.78\).

\smallskip\noindent\emph{Local transfer.}
Mark any candidate side.
If the opposite tile has reserve at least \(d\), let it pay directly.
Only a genuine pentagon or hexagon can fail this test: use the
baseline reserves and the heptagon cap in the other cases.
A cheap receiving hexagon cannot have rounded steps \(2,2\) at
the marked side. Use the inward bound \eqref{eq:reverse} at \(y=.06\).
For two rounded \(2\)-steps the angle and support bounds above
give \(l_0<1.087\), \(K<0.942\). Thus
\(
 l\le (u_6+d-2\sqrt{A_6-1.087y-0.942y^2})/y<0.65.
\)
A cheap pentagonal recipient has only one rounded step \(2\);
a cheap hexagonal recipient likewise has a rounded step \(3\) at
some endpoint of the long mark. At that endpoint the third tile
has exterior turn at most \(\beta=q+0.282\). A six-edge tile
with this angle cannot be cheap by the balanced-hexagon estimate.
For \(k=5,7\) the Euclidean tangent area is at least
\(\tan(\beta/2)+(k-1)\tan((2\pi-\beta)/(2(k-1)))\), by Jensen
and the decrease of this expression as the small turn increases.
It gives reserve greater than \(d\) in both cases. The other
counts have the baseline reserve. This proves the local transfer statement.
\end{proof}

\begin{lemma}[Alternating side means]\label{lem:alternating-means}
A convex hexagon with mean side length \(a\) on the odd sides and
\(b\) on the even sides has area at most
\(\sqrt3(a^2+b^2+4ab)/4\).
\end{lemma}
\begin{proof}
We include the averaging argument for this special case.
For six prescribed positive lengths, a polygon of maximum area
is cyclic (the classical fixed-side-length polygon inequality;
see, e.g., \cite[Section~5, (5.1)]{Sarkaria}). Its area is invariant
under a permutation of the lengths: permute the six corresponding
central arcs. Place any two unequal lengths belonging to one
of the alternating classes consecutively. With the chord joining
their outer endpoints fixed, replace the triangle formed by these
sides by one with the same base and equal remaining sides of the
same total length. Heron's formula shows that its area does not
decrease, and the new triangle lies on the opposite side of the
base from the rest of the convex polygon. A cyclic maximizer for the new six lengths, rearranged
back into alternating classes, has at least this area.
Repeat, averaging a largest and smallest length of each class.
The sums are preserved, and the sum of squared deviations within
a class decreases by half the square of the difference being
averaged. Hence the lengths converge within their classes to
\(a,b,a,b,a,b\). The polygons can be translated to a common bounded
disk, and a limiting polygon has at least the original positive
area. It too is cyclic: the circumcircles remain bounded along
a subsequence because three limiting vertices are noncollinear.

In this alternating cyclic hexagon the central angles of
successive sides sum to \(120^\circ\), so the interior angles
are \(120^\circ\). Join alternate vertices. The equilateral
triangle thus formed has squared side \(a^2+b^2+ab\), and each
of the remaining triangles has area \(\sqrt3 ab/4\). The sum is
\(\sqrt3(a^2+b^2+4ab)/4\), as required.
\end{proof}

\subsection{The regular tetradecagon without directional restrictions}

\begin{theorem}\label{thm:tetradec-full}
Let \(W=V_{14}\). For every normal tiling \(\mathcal T\) of the
plane by convex tiles of unit area,
\[
 \liminf_{R\to\infty}
 \frac{1}{N_R}\sum_{F\in\mathcal F_R}P_M(F)\ \ge\ 2\sqrt{A_6(W)}.
\]
The bound is attained by a tiling by translates of a centrally
symmetric minimizing hexagon of unit area.
\end{theorem}
\begin{proof}

We continue with \(q=\pi/7\), \(d=7/4000\), \(u_k=2\sqrt{A_k(W)}\),
\(\ell=\ell_{14}\), and \(s(F)=P_M(F)-\ell(k(F))\).
In this proof an \emph{unsubdivided \(k\)-gon} has exactly \(k\)
genuine sides and \(k\) graph edges. A \emph{source} is an
unsubdivided pentagon with all vertices trivalent and \(s(F)<0\).
Its deficit is less than \(d\). Proposition~\ref{prop:tetra-single}
and its proof give the normal-error bounds, the rounded turn list
\(2,3,3,3,3\) for each source, and the geometry for redirecting a
mark away from an opposite tile with reserve below \(d\). The three
source sides flanked by steps \(3,3\) are the \emph{candidate sides}.
The side-count bounds in Lemma~\ref{thm:tetragrid}
and the heptagonal long-edge estimate of
Lemma~\ref{lem:baseline} will cover the other baseline
cases.

The single-transfer statement alone does not control several marks
arriving at one tile. The proposition gives three long candidate sides. We establish
simultaneous receipt budgets, choose one mark per source by a
matching, and redirect marks that cannot be paid across their side. The \emph{opposite tile} shares the marked
side with the source; the \emph{payer} is either that tile or the
third tile at a selected endpoint.

\paragraph{Local geometry and budgets for simultaneous receipts.}
A mark costs \(d\). A payer can receive at most one direct mark
per graph edge and at most two redirected marks per vertex, one
from each of the other tiles at that trivalent vertex.
If the opposite tile has reserve \(<d\), use the redirect
from Proposition~\ref{prop:tetra-single}: the source and opposite
tile both round to step \(3\) at the chosen endpoint. Their common
normal has the same error modulo \(q\) on the two sides, and its
error cancels when their turns are added. Hence the third tile,
after a grid symmetry, has consecutive side normals of angles
\(e,q+f\) with \(|e|\le0.041\), \(|f|\le0.100\), so its turn is
at most \(\beta=q+0.141\). The same conclusion holds when a tile
has two adjacent direct marks: the two sources then supply the
two step-\(3\) turns at that trivalent vertex (in this case both
errors are at most \(0.041\)). We will also use redirects that
give a smaller turn, at most \(0.141\); those are dealt with below.

For example, write the directions of the two outer rays and the
shared ray, in cyclic order through the source and opposite tile,
as \(a_0+\alpha,b_0+\eta,c_0+\gamma\), where \(b_0-a_0=c_0-b_0=4q\)
in the step-\(3\) case. Their two interior angles sum to
\(8q+(\eta-\alpha)+(\gamma-\eta)=8q+\gamma-\alpha\).
The third tile has interior angle \(6q-\gamma+\alpha\), since the
three interior angles sum to \(14q\). Subtracting from \(\pi=7q\)
gives its exterior turn \(q+\gamma-\alpha\).
The three directions here are lifted from the source through the
shared ray to the opposite tile, clockwise in the schematic.
Passing from the rays to outward normals changes the relevant
angles by fixed quarter-turns and leaves the errors unchanged.
Figure~\ref{fig:tetra-cancel}
shows the three sectors. Either a direct receiver or a redirected
receiver may see a graph edge that is only part of its genuine
side; the small-turn tests below apply only to unsubdivided tiles,
and the baseline estimates cover the subdivisions.

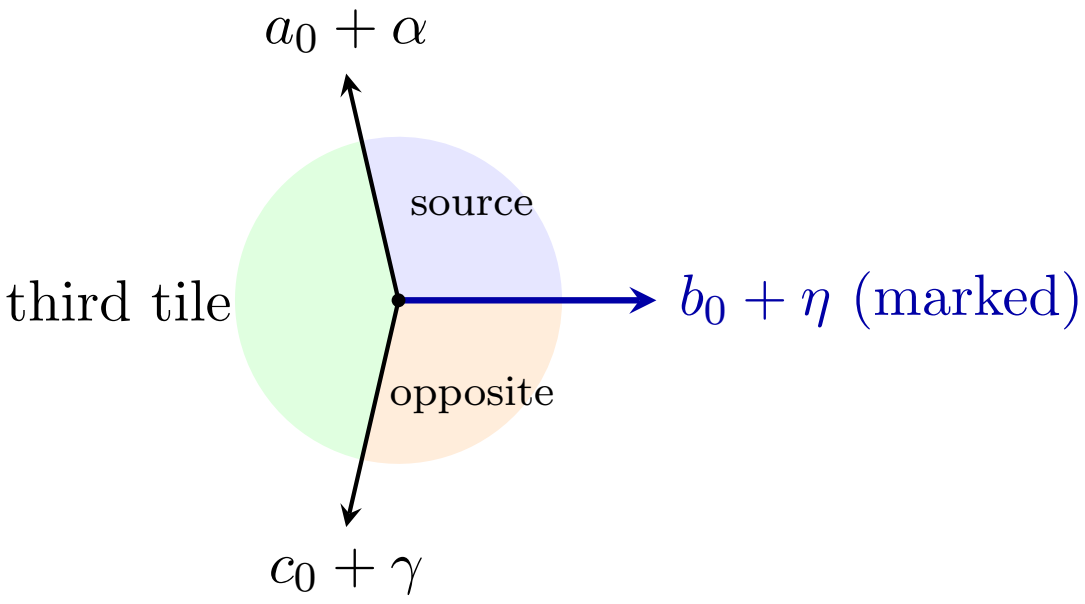
\begin{figure}[htbp]
\centering
\begin{tikzpicture}[x=1.04cm,y=1.04cm,>=stealth]
 \fill[blue!10] (0,0)--(0:1.04) arc[start angle=0,end angle=103,radius=1.04]--cycle;
 \fill[orange!14] (0,0)--(-103:1.04) arc[start angle=-103,end angle=0,radius=1.04]--cycle;
 \fill[green!12] (0,0)--(103:1.04) arc[start angle=103,end angle=257,radius=1.04]--cycle;
 \draw[thick,->] (0,0)--(103:1.48) node[above] {\(a_0+\alpha\)};
 \draw[blue!65!black,very thick,->] (0,0)--(0:1.64) node[right] {\(b_0+\eta\) (marked)};
 \draw[thick,->] (0,0)--(-103:1.48) node[below] {\(c_0+\gamma\)};
 \fill (0,0) circle (1.3pt);
 \node at (52:.76) {\scriptsize source};
 \node at (-52:.76) {\scriptsize opposite};
 \node[anchor=east] at (-.93,0) {third tile};
\end{tikzpicture}
\caption{At a trivalent endpoint the shared-ray error \(\eta\)
enters the two turns with opposite signs. The outer-ray errors
control the turn at the final payer. The picture displays the
rounded step-\(3\), step-\(3\) arrangement.}
\label{fig:tetra-cancel}
\end{figure}

If an unsubdivided \(k\)-gon has \(r\) distinct turns at most \(\gamma\),
where \(0<\gamma<2\pi/k\) and \(1\le r<k\), Jensen's inequality
on the two groups of turns gives an area bound on the disk
tangent enclosure,
\[
 J(k,r;\gamma)
 =r\tan(\gamma/2)+(k-r)\tan\!\left(\frac{2\pi-r\gamma}{2(k-r)}\right).
\]
Indeed the bound as a function of the mean of the designated
small turns decreases up to the overall mean.
Since \(W\) contains the disk, the reserve is at least
\(2\sqrt{J(k,r;\gamma)}-\ell(k)\). It suffices to select any \(r\)
of the small turns, even if there are additional ones.
For \(\gamma=\beta\) the following inequalities follow by interval
evaluation; every printed lower bound is rounded down:
\[
\begin{array}{ccc|ccc}
 k&r&\text{reserve exceeds}&k&r&\text{reserve exceeds}\\ \hline
 5&1&.04087&6&2&.02745\\
 6&3&.10392&7&1&.00771\\
 7&2&.01936&7&3&.03881
\end{array}
\]
For \(\gamma=0.141\), \(r=1\) and \(k=5,6,7\), the reserve
exceeds \(3kd\). For graph counts \(3,4,\ge8\), and for
\(k=5,6,7\) with any subdivision, the baseline
\(3kd\) bounds of Lemma~\ref{thm:tetragrid}
apply in arbitrary directions: they use only the area profile or
the bound \(u_{k-1}\), not rounded steps. They cover all receipts.

For an unsubdivided hexagon with consecutive normal angles
\(e,q+f\) as above, the reserve exceeds \(8d\).
Suppose instead the support enclosure has area at most
\(M=((u_6+8d)/2)^2\). Keep the two prescribed normals fixed.
By Lemma~\ref{lem:finite-support}, the other four normals in a
minimum are on the grid, since \(A_5\) and
\(2+4\tan(\pi/8)\) exceed \(M\).

If another turn is at most \(\beta\), the Jensen bound
\(J(6,2;\beta)\) already supplies more than \(8d\).
Otherwise every other nominal grid step is at least two.
Write the five other gaps as
\[
 aq+e,\quad bq-f,\quad j_1q,\ j_2q,\ j_3q ,
 \qquad a,b,j_i\ge2,\quad a+b+j_1+j_2+j_3=13.
\]
The middle prescribed gap is \(q+f-e\).
The two flanking gaps exceed it for the full error ranges.
The disk-tangent area, the sum of the tangents of the half-gaps,
increases with \(e\) and decreases with \(f\) by convexity of
tangent. Lower it by taking \(e=-.041\), \(f=.100\).
In the other five gaps the shifts are now
\(-.041,-.100,0,0,0\). If a nominal step is at least four,
another is two; the actual gap difference exceeds \(q\).
Transferring one step from the larger to the smaller decreases
the tangent sum. Repeating leaves exactly the steps
\(2,2,3,3,3\). Convexity also shows that the negative shifts
are most favorable on the larger gaps. Consequently the
disk-tangent area is bounded below by
\[
 \tan((q+.141)/2)+\tan((3q-.041)/2)
  +\tan((3q-.100)/2)+2\tan(q)+\tan(3q/2).
\]
This exceeds \(3.5475987\), while \(M<3.5475653\), a
contradiction. The argument uses only convex balancing, not the
individual configurations of the four free normals.

An unsubdivided pentagon at a vertex with turn at most \(\beta\) has enough
reserve for all receipts. For an unsubdivided hexagon with one distinct
redirect vertex the \(8d\) bound covers six direct and at most
two redirected marks; with two distinct redirect vertices the
\(J(6,2;\beta)\) bound covers at most ten marks; with at least
three, \(J(6,3;\beta)\) covers all eighteen possible marks.
The \(8d\) bound also covers a direct-only hexagon with adjacent
direct marks.

For an unsubdivided heptagon let \(r\) be the number of distinct
redirect vertices, \(t\) the number of redirected marks and \(j\)
the number of direct marks. Each redirected mark forbids a direct
receipt on the payer edge shared with its source: that source
marked the edge meeting the opposite tile, not the payer edge.
At a single vertex these forbidden edges are distinct, and an
edge can be forbidden at most twice, once from each endpoint.
If \(r=1\), the \(t\) forbidden edges are distinct, giving
\(j+t\le7\). If \(r=2\), at least \(\lceil t/2\rceil\) edges
are forbidden and \(t\le4\), giving
\(j+t\le7+\lfloor t/2\rfloor\le9\). For \(r=0,1\), if a direct mark occurs, the
heptagonal cap of Lemma~\ref{lem:baseline} gives
reserve \(>7d\); if \(r=1\) and there is no direct mark,
\(J(7,1;\beta)\) covers both possible redirects.
For \(r=2\) use \(J(7,2;\beta)\); for \(r\ge3\) the bound
\(J(7,3;\beta)\) covers all \(21\) possible marks. If any one
redirect gives a turn at most \(0.141\), the stronger bound
\(>3kd\) noted above suffices on its own. The principal small-turn budgets are
summarized below. Here \(r\) counts distinct redirect vertices,
\(j\) counts direct receipts, and \(t\) counts redirects.
\begin{center}\small
\begin{tabular}{@{}>{\raggedright\arraybackslash}p{.37\linewidth}>{\raggedright\arraybackslash}p{.21\linewidth}>{\raggedright\arraybackslash}p{.35\linewidth}@{}}
\toprule
Final payer & Largest relevant bill & Reserve supplied by\\
\midrule
Pentagon with a small turn & \(15d\) & \(J(5,1;\beta)\)\\
Hexagon, \(r=1,2,\ge3\) & \(8d,10d,18d\) &
Two-normal test; \(J(6,2;\beta),J(6,3;\beta)\)\\
Heptagon, \(r\le1,\ j>0\) & \(7d\) & Long-edge cap\\
Heptagon, \(r=1,\ j=0\) & \(2d\) & \(J(7,1;\beta)\)\\
Heptagon, \(r=2,\ge3\) & \(9d,21d\) &
\(J(7,2;\beta),J(7,3;\beta)\)\\
Baseline counts or subdivisions & \(3kd\) & \(u_k\) or \(u_{k-1}\)\\
\bottomrule
\end{tabular}
\end{center}
The first five rows apply to unsubdivided polygons only; subdivided
boundaries use the last row. For \(J(k,r;\beta)\) entries the supplied
reserve is \(2\sqrt{J(k,r;\beta)}-\ell(k)\).

\paragraph{Rerouting one of two marks at a hexagon.}
After the sources have selected sides, but before any routing,
suppose an unsubdivided hexagon lies opposite exactly two marks and
has reserve in \([d,2d)\). Its two marked edges cannot be
adjacent by the \(8d\) bound; we show that one charge can be
redirected in a manner covered by the same preceding budgets.
For perimeter at most \(u_6+2d\), use the forced-normal argument
of Proposition~\ref{prop:tetra-single} with error \(0.100\).
The fourth row of \eqref{eq:tetra-normal-table} gives
the bound \(.100\) on all normal errors. As before a rounded
step at least seven is impossible.
If neither marked side has a rounded step at least three
at an endpoint, four distinct rounded turns are at most two.
Any nonbalanced list of six steps of this kind majorizes
\((2,2,2,2,2,4)\), so the last row of the angular
majorization table rules it out.
For the remaining list \(2,2,2,2,3,3\) both marked edges
therefore have two step-\(2\) ends. A marked side has error
\(<0.041\) from its source, so its turns lie in
\(2q\pm 0.141\). Its supporting-side length is at most
\[
 L=\frac{2(h(0.100)-\cos(2q+0.141))}{\sin(2q+0.141)},
 \qquad K=\cot(2q-0.141)
\]
bounds the cotangent half-sum. For this length bound, use that
\(p\ge1\), \(p'\le h(0.100)\) in the half-side formula,
that these turns are acute, and that
\((h(0.100)-\cos\alpha)/\sin\alpha\) increases throughout this
turn interval. The inward cut estimate in
Proposition~\ref{prop:tetra-single} with \(y=0.08\)
then gives an actual side length
\[
 \frac{u_6+2d-2\sqrt{A_6-Ly-Ky^2}}{y}<0.726,
\]
contrary to the source length. Hence an endpoint of one marked
side has step at least \(3\). Redirect that mark there and retain
the other. A step \(3\) gives the earlier angle-error configuration
\(e,q+f\) at the payer. A step \(4\) gives a payer turn at
most \(0.141\) by the same cancellation. A step of \(5\) or
more is impossible there, since the payer would have negative
turn even after allowing the error \(0.141\).

\paragraph{Three alternating marks at a hexagon.}
An unsubdivided hexagon with three pairwise nonadjacent marks has
reserve greater than \(3d\). Otherwise its normed perimeter,
and hence its Euclidean perimeter, is at most \(P_*=u_6+3d\).
Scale it to Euclidean perimeter \(P_*\); its area remains at
least one, and its three alternating marked lengths are still
\(>0.78\). Write \(a,b\) for the mean lengths of the alternating
classes. Lemma~\ref{lem:alternating-means} bounds the area by
\(\sqrt3(a^2+b^2+4ab)/4\).
At fixed \(a+b=P_*/3\) this decreases with \(a>P_*/6\).
Substituting \(a=0.78>P_*/6\) gives an upper bound
less than \(0.998903<1\), the required contradiction.

\paragraph{Choosing the marks.}
Call an unsubdivided pentagon with reserve in \([d,2d)\)
\emph{vulnerable}. Call one of its edges eligible if that edge is
a candidate side of an opposite source. A vulnerable pentagon
has at most two eligible edges: two adjacent eligible edges would
force the small turn used in the pentagonal budget and give
reserve greater than \(15d\), even before either mark is chosen.
The three opposite tiles along a source's candidate sides are
distinct, since two convex tiles cannot share two noncollinear
segments. Whenever a source has a candidate side whose opposite
tile is not vulnerable, mark such a side. On the bipartite graph
of remaining sources and their vulnerable neighbors, each source
has degree three and each vulnerable neighbor has degree at most
two. Thus \(3|U|\le 2|N(U)|\) for each set \(U\) of remaining
sources, and Hall's theorem assigns them distinct vulnerable
neighbors. This gives one mark per source and at most one mark
opposite any vulnerable pentagon.

In a disk patch, apply the matching only to sources at least twice
the common diameter bound from the boundary. This omits only
\(O(R)\) sources and keeps both the opposite tile and any possible
payer in the patch.

\paragraph{Routing the marks.}
Count the marks opposite each tile before redirecting any of them.
The following rule is applied only once, to this original list:
a redirected charge is never redirected again.
\begin{enumerate}
\item If the opposite tile has reserve below \(d\), redirect every
mark opposite it as in Proposition~\ref{prop:tetra-single}.
\item If the opposite tile is an unsubdivided hexagon with reserve
in \([d,2d)\) and exactly two marks, redirect one at the endpoint
found above and leave the other direct.
\end{enumerate}
\begin{figure}[htbp]
\centering
\begin{tikzpicture}[scale=.85,font=\scriptsize,>=stealth]
\begin{scope}
\coordinate (V) at (0,0);
\fill[blue!10] (V)--(0,1.55)--(-1.6,-.65)--cycle;
\fill[orange!12] (V)--(0,1.55)--(1.6,-.65)--cycle;
\fill[green!14] (V)--(-1.6,-.65)--(1.6,-.65)--cycle;
\draw (0,1.55)--(V)--(-1.6,-.65) (V)--(1.6,-.65);
\draw[blue!65!black,very thick] (V)--(0,1.55);
\draw[red!65!black,dashed,very thick] (V)--(-1.6,-.65);
\draw[->,very thick,blue!60!black] (-.52,.62) to[bend right=23] (-.05,-.38);
\node at (-1.07,.35) {source};
\node at (.84,.35) {opposite};
\node at (.69,-.45) {payer};
\node[below,align=center] at (0,-.8) {I: opposite reserve \(<d\)\\redirect every original mark};
\end{scope}
\begin{scope}[xshift=4.8cm]
\coordinate (V) at (0,.9); \coordinate (A) at (1.2,.45); \coordinate (B) at (1.2,-.45);
\coordinate (C) at (0,-.9); \coordinate (D) at (-1.2,-.45); \coordinate (E) at (-1.2,.45);
\filldraw[fill=orange!12] (V)--(A)--(B)--(C)--(D)--(E)--cycle;
\filldraw[fill=blue!10] (V)--(A)--(1.0,2.0)--cycle;
\filldraw[fill=blue!10] (C)--(D)--(-1.0,-1.85)--cycle;
\filldraw[fill=green!14] (V)--(1.0,2.0)--(-1.25,1.68)--(E)--cycle;
\draw[blue!65!black,very thick] (V)--(A) (C)--(D);
\draw[red!65!black,dashed,very thick] (V)--(1.0,2.0);
\draw[blue!60!black,very thick,->] (.7,1.14) to[bend right=18] (-.15,1.22);
\draw[blue!60!black,very thick,->] (-.62,-1.14)--(-.32,-.46);
\node at (.12,.05) {opposite hexagon};
\node at (-.33,1.54) {payer};
\node[below,align=center] at (0,-1.85) {II: exactly two marks, reserve in \([d,2d)\)\\redirect one, retain the other};
\end{scope}
\begin{scope}[xshift=9.6cm,yshift=.25cm]
\draw[blue!65!black,very thick] (-.8,.65)--(-.8,1.0);
\draw[red!65!black,very thick,dashed] (-.8,.12)--(-.8,.47);
\draw[blue!60!black,very thick,->] (-.8,-.4)--(-.8,-.05);
\node[anchor=west] at (-.62,.83) {original mark};
\node[anchor=west] at (-.62,.30) {forbidden direct};
\node[anchor=west] at (-.62,-.22) {final payment};
\end{scope}
\end{tikzpicture}
\caption{The two redirection rules: the shaded green tile is the
final payer of a redirected mark. A red dashed edge cannot carry
a direct receipt from that source, which chose the blue edge
instead. All marks and destinations refer to the initial selection.}
\label{fig:routing}
\end{figure}
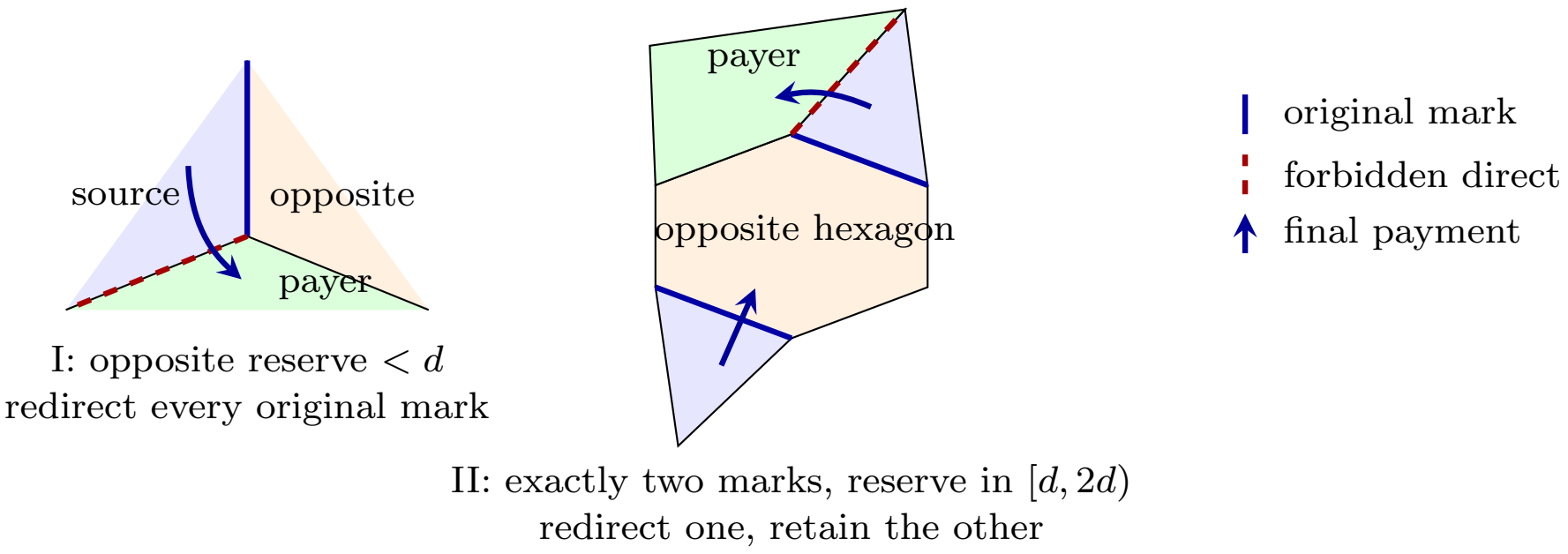
In both cases the redirected payer has either the two-normal
configuration described above or a turn at most \(0.141\);
see Figure~\ref{fig:routing}. The simultaneous-receipt budgets
already count all direct and redirected receipts together. They also cover heptagons and the
baseline classes. It remains to check unsubdivided pentagons and
hexagons receiving only direct marks.

\begin{center}\small
\begin{tabular}{@{}>{\raggedright\arraybackslash}p{.28\linewidth}>{\raggedright\arraybackslash}p{.64\linewidth}@{}}
\toprule
Direct-only payer & Why the reserve suffices\\
\midrule
Pentagon with adjacent marks &
The small-turn bound covers every possible receipt.\\
Pentagon without adjacent marks &
At most two marks remain. A vulnerable pentagon gets at most one;
any other pentagon retaining a mark has reserve at least \(2d\).\\
Hexagon with adjacent marks &
The two-normal bound supplies more than \(8d\).\\
Hexagon without adjacent marks &
At most three marks remain. One is covered by reserve at least \(d\).
If two remain, the routing rule ensures reserve at least \(2d\).
Three alternating marks force reserve greater than \(3d\).\\
\bottomrule
\end{tabular}
\end{center}
Thus every selected source is paid for without exceeding any payer's
reserve.

The common accounting estimate \eqref{eq:common-account}, with
\(2c_{14}>4d\), now proves the sharp inequality.
\end{proof}

\section{A bound for every norm and every tiling}
The first inequality below uses only three areas of the particular
isoperimetrix. Busemann's normed isoperimetric inequality
\cite{Busemann} gives \(P_M(C)\ge2\sqrt{\area W}\) for each cell.
The shape-dependent bound improves on this benchmark whenever
\(A_6(W)>\area W\). L\'angi and Wang obtain the exact first-moment
factor under their weak Dowker hypothesis and the exact second-moment
inequality for every norm \cite{LW}. The present estimate applies
to the first moment for every \(W\).
\begin{theorem}\label{thm:universal}
Let \(w=\area{W}\), \(b=A_4(W)\), and \(a=A_6(W)\). Then
\begin{equation}\label{eq:universal}
 \avp(\cT)\ \ge\ 2\,\frac{a+\sqrt{wb}}{\sqrt w+\sqrt b}
 \ \ge\ \rho\,h(W),\qquad
 \rho=\frac{2(4/3)^{1/4}}{1+\sqrt{4/3}}
       =0.9974192818\ldots .
\end{equation}
\end{theorem}
\begin{proof}
We need the following two geometric bounds.
\begin{equation}\label{eq:petty}
 b\le\tfrac43 w,\qquad A_3\ge\tfrac32 a .
\end{equation}
The first follows from Petty's circumscribed parallelogram theorem
for centrally symmetric planar convex bodies \cite{Petty,FG}.
For the second, take any triangle \(T\supset W\). Since \(W=-W\)
about the chosen origin, also \(-T\supset W\). The centrally
symmetric polygon \(J=T\cap(-T)\) encloses \(W\) and has at most six
sides. Let \(G\) be the affine automorphism cyclically permuting the
vertices of \(T\), and let \(g\) be its centroid. The Minkowski
average \((J+GJ+G^2J)/3\) lies in \(T\), is symmetric about \(g\)
and has area at least \(\area{J}\) by Brunn--Minkowski. It therefore
lies in \(T\cap(2g-T)\). The latter omits three corner triangles of
area \(\area{T}/9\) each. This proves \(a\le\area{J}\le2\area{T}/3\).

Write \(d=\sqrt w+\sqrt b\), and let \(F(x)=(x+\sqrt{wb})/d\).
On \(w\le x\le b\) the square root lies above its chord \(F\), since
\[
 \sqrt x-F(x)=\frac{(\sqrt x-\sqrt w)(\sqrt b-\sqrt x)}d .
\]
Put \(s=A_7-A_6\le0\). By discrete convexity,
\(A_k\ge a+s(k-6)\), so for \(k\ge4\)
\(\sqrt{A_k}\ge\ell(k):=F(a)+s(k-6)/d\).
For \(k=3\), \eqref{eq:petty} and \(a\ge w\) give
\[
 \sqrt{A_3}-\sqrt b\ge\sqrt a-\sqrt w
 \ge (a-A_7)/d=-s/d .
\]
For the first inequality use
\((\sqrt{3/2}-1)\sqrt a\ge(\sqrt{4/3}-1)\sqrt w\).
Thus \(\sqrt{A_3}\ge\ell(4)-s/d=\ell(3)\) as well.
Summing \eqref{eq:cell} and using \eqref{eq:euler} for the nonincreasing
affine function \(\ell\) gives the first inequality in
\eqref{eq:universal}. Finally,
\[
 \frac{F(a)}{\sqrt a}\ge\frac{2(wb)^{1/4}}{\sqrt w+\sqrt b}
        =\frac{2(b/w)^{1/4}}{1+\sqrt{b/w}} .
\]
The last expression decreases for \(b/w\ge1\). Apply \eqref{eq:petty}.
\end{proof}

\subsection*{Equality and the uniform factor}
The explicit factor guarantees \(99.741928\%\) of the hexagonal
benchmark. Its deficit is at most \(0.258072\%\), with these
percentages rounded outwards. For \(w<b\), a \(k\ge4\) attains
equality in the chord and discrete supporting-line steps only if
\(A_k\in\{w,b\}\) and \(A_k=a+s(k-6)\). If \(a=w\), the
shape-dependent estimate is exactly \(h(W)\), as happens for a
centrally symmetric hexagonal isoperimetrix.

The explicit uniform constant admits a strict improvement.
Equality in the last two estimates would require simultaneously
\(a=\sqrt{wb}\) and \(b=4w/3\). The latter forces equality in
Petty's theorem, hence \(W\) is an affine-regular hexagon
\cite{Petty,FG}. It then has \(a=w<\sqrt{wb}\).
Moreover the ratio
\[
        \frac{a+\sqrt{wb}}{\sqrt a(\sqrt w+\sqrt b)}
\]
attains a minimum over centrally symmetric convex bodies up to
linear changes of coordinates. To see compactness, choose
\(v_1,v_2\in W\) maximizing \(|\det(v_1,v_2)|\) and send them to
the coordinate basis. The normalized bodies contain
\(\conv\{\pm e_1,\pm e_2\}\) and lie in \([-1,1]^2\) by maximality.
Their Hausdorff closure is compact by the Blaschke selection
theorem and has the same inclusions.
On this class Hausdorff convergence gives multiplicative inclusions
\((1-\epsilon)W\subset W_j\subset(1+\epsilon)W\) with
\(\epsilon\to0\), by the common inradius and support functions.
Monotonicity and homogeneity give continuity of the three areas.
The displayed ratio is affine invariant, so its minimum is strictly
greater than \(\rho\). This argument does not evaluate the minimum.

\section{Two cells per translation period}
For one translation orbit, Fedorov's classification gives a
parallelogram or a centrally symmetric hexagon, as recalled in
\cite[Section~5]{CN}. Cesaroni and Novaga prove that an anisotropic
isoperimetric lattice fundamental domain can always be chosen of
one of these two forms \cite[Proposition~5.4]{CN}. The \(k\)-transitive
classification studies the quotient by a group of tiling symmetries
\cite{GS,Huson}. Here the specified group consists only of lattice
translations. Rotations or reflections can identify tiles from
different translation orbits. Our statement bounds the number of
sides of each tile in an equal-area realization using the covolume.
\begin{theorem}\label{thm:two}
If a rank-two translation lattice of a convex unit-area tiling has at
most two orbits of cells, every cell has at most six genuine sides.
In particular \(P_M(C)\ge h(W)\) for each cell and for every norm,
without a weak Dowker hypothesis. Sides may meet in proper subsegments.
\end{theorem}
\begin{proof}
If there is one orbit, pass to an index-two sublattice. With precisely
two orbits write the tiling as the two families \(K+\Lambda\) and
\(L+\Lambda\), with one representative from each. The covolume of
\(\Lambda\) is two, by integration over a period parallelogram.

First consider contacts of \(K\) with its own translates. For any
two chord vectors \(v,w'\in K-K\),
\begin{equation}\label{eq:chords}
 2\area{K}\ge|\det(v,w')|.
\end{equation}
Take a segment representing \(v\) as a base. The triangles from its
endpoints to the two extreme support lines parallel to the base have
disjoint interiors and lie in \(K\). Their total area is half the base
length times the perpendicular width, which is at least
\(\tfrac12|\det(v,w')|\). If \(v,w'\) are independent and equality
holds, \(K\) is the convex hull of the base endpoints and the two
extreme points chosen as apices. This follows
because that hull is contained in \(K\) and already has its area.

Suppose \(K\) has at least five genuine sides. Two independent
contact vectors in \(\Lambda\cap(K-K)\) would have determinant of
absolute value at least \(\det\Lambda=2=2\area{K}\), contradicting
the strict case of \eqref{eq:chords}. Thus all nonzero self-contact
vectors lie on one line. They lie on \(\partial(K-K)\) since the
interiors of distinct tiles are disjoint. As \(0\in\inte(K-K)\),
each ray of the line meets this boundary once, leaving at most two
opposite vectors. Each such translate meets \(K\) in at most
one line segment. It accounts for at most one genuine side of \(K\).

Next consider contacts with \(L+\Lambda\). The convex polygon
\(K-L\) has no lattice point in its interior, since
\(\inte(K-L)=\inte K-\inte L\). If \(K\) shares a segment of positive
length with \(L+\lambda\), take a point \(p\) inside that segment.
For its outward normal \(u\) on \(K\), \(p\in\relint F_K(u)\) and
\(p-\lambda\in\relint F_L(-u)\), where \(F_B(u)\) is the support
face of \(B\). The face \(F_{K-L}(u)=F_K(u)-F_L(-u)\) is a segment.
If \(t\) is a unit tangent to it, then \(p\pm\epsilon t\in F_K(u)\)
for small \(\epsilon>0\). Subtracting the fixed point \(p-\lambda\)
shows that \(\lambda\pm\epsilon t\) both belong to \(F_{K-L}(u)\).
Thus \(\lambda\) lies in its relative interior.

At most four different sides of \(K-L\) can have such lattice points.
Among five there would be two in the same class modulo \(2\Lambda\).
Their midpoint would be a lattice point strictly inside \(K-L\),
because the points lie in relative interiors of different sides.
This is the planar lattice-parity argument, also used in the theory
of lattice-free sets \cite{Averkov}. Thus the other orbit can account
for at most four different outward normals of \(K\).
Every genuine side is covered by its intersections with finitely
many neighbors. A finite set of point contacts cannot cover its
relative interior, so it contributes one of the counted normals.
In total \(K\) has at most \(2+4=6\) sides.
Interchanging \(K,L\) proves the same for \(L\). The perimeter
conclusion follows from \eqref{eq:cell} and \(A_k\ge A_6\) for
\(k\le6\).
\end{proof}

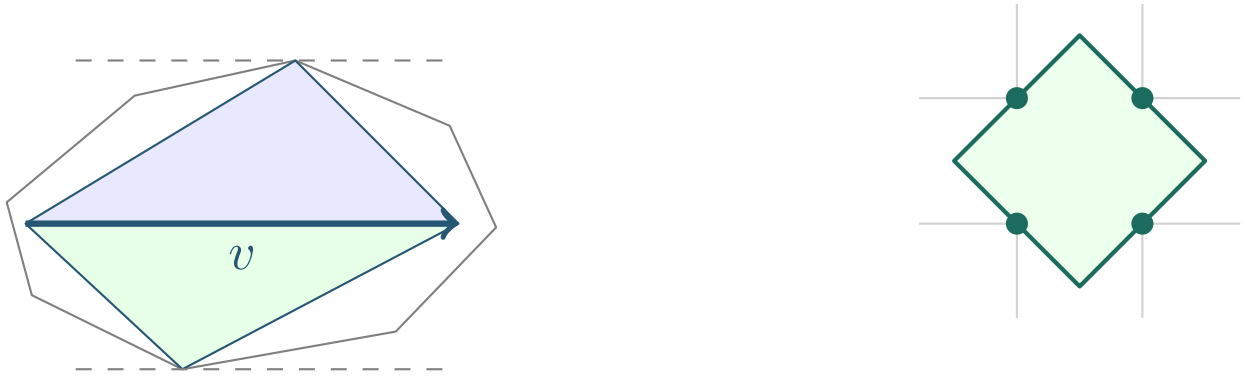
\begin{figure}[ht]
\centering
\begin{tikzpicture}[scale=.83,font=\small,line join=round]
\definecolor{hblue}{RGB}{37,87,117}
\definecolor{hgreen}{RGB}{27,108,94}
\begin{scope}
\coordinate (A) at (-1.9,0);
\coordinate (B) at (1.55,0);
\coordinate (U) at (.25,1.3);
\coordinate (V) at (-.65,-1.16);
\fill[blue!9] (A)--(B)--(U)--cycle;
\fill[green!10] (A)--(B)--(V)--cycle;
\draw[gray] (-2.05,.17)--(-1.03,1.02)--(U)--(1.48,.78)--(1.85,-.03)--(1.05,-.86)--(V)--(-1.85,-.57)--cycle;
\draw[hblue] (A)--(U)--(B)--(V)--cycle;
\draw[very thick,hblue,->] (A)--node[below] {\(v\)}(B);
\draw[dashed,gray] (-1.5,1.3)--(1.45,1.3) (-1.5,-1.16)--(1.45,-1.16);
\end{scope}
\begin{scope}[xshift=6cm]
\draw[gray!35,step=1] (-.78,-.75) grid (1.78,1.75);
\filldraw[fill=green!7,draw=hgreen,thick] (-.5,.5)--(.5,1.5)--(1.5,.5)--(.5,-.5)--cycle;
\foreach \x/\y in {0/0,1/0,0/1,1/1}{\fill[hgreen] (\x,\y) circle (2.5pt);}
\end{scope}
\end{tikzpicture}
\caption{The two triangles in \eqref{eq:chords} use the same base.
On the right, a lattice-free quadrilateral has contacts in the four
different parity classes of \(\ZZ^2\).}
\end{figure}

\section{Reducing the remaining first-moment obstruction}\label{sec:reduction}
Here we retain the hypotheses of Question~\ref{ques:first-moment}:
the tiling is normal, the tiles are convex, and each has area one.
In this section a quadrilateral or a pentagon refers to the number
of \emph{graph edges}, unless stated otherwise. A cell is called
\emph{entirely trivalent} when all of its graph vertices have degree
three in the full tiling.

\begin{theorem}[An all-norm defect bound]\label{thm:allnorm-charges}
Put \(w=|W|\), \(a=A_6(W)\), \(b=A_4(W)\), and let
\[
 c=\sup_{j\ge7}\frac{u_6-u_j}{j-6},
 \qquad
 \tau=\frac{\sqrt b-\sqrt w}{\sqrt b+\sqrt w}\le7-4\sqrt3.
\]
Let \(Q_R\) and \(B_R\) count, respectively, the entirely trivalent
four- and five-edge cells wholly inside the disk of radius \(R\).
With \(X=\sum_v(d(v)-3)\) as in Lemma~\ref{lem:euler},
\begin{equation}\label{eq:allnorm-charges}
 \sum_{C\in\cT(R)}(P_M(C)-h(W))
 \ge c\{(2-8\tau)X-\tau(2Q_R+B_R)\}-O(R).
\end{equation}
In particular the sharp mean-perimeter inequality holds in every
norm if all four- and five-edge cells meet a vertex of degree at
least four. More generally, it holds if \(Q_R+B_R=o(N_R)\).
\end{theorem}

\begin{proof}
Use the affine comparison \(m(k)=u_6+c(6-k)\).
By definition \(u_k\ge m(k)\) for \(k\ge6\).
Let \(g=A_6-A_7\). Discrete convexity of \(A_k\) gives
\(A_j\ge a-(j-6)g\) for \(j\ge7\), and
\(A_i\ge a+(6-i)g\) for \(i<6\). In particular
\(g\le(b-a)/2\). For \(j\ge7\),
\[
 \frac{u_6-u_j}{j-6}
 =\frac{2(a-A_j)}{(j-6)(\sqrt a+\sqrt{A_j})}
 \le\frac{2\min\{a-w,g\}}{\sqrt a+\sqrt w}.
\]
Writing \(z=a-w\) and \(B=b-w\) gives
\(2\min\{z,(B-z)/2\}\le2B/3\).
Petty's bound \(b\le4w/3\), recalled in \eqref{eq:petty}, yields
\(c\le\sqrt w/9\).
The triangle estimate \(A_3\ge3a/2\) from \eqref{eq:petty}
implies
\[
 u_3-u_6 \ge 2(\sqrt{3/2}-1)\sqrt w >3c .
\]
Thus triangles never have a deficit. For \(i=4,5\), use \(A_i\le b\)
to obtain
\[
 u_i-u_6\ge (6-i)\frac{2g}{\sqrt a+\sqrt b}
     \ge (6-i)c\frac{\sqrt a+\sqrt w}{\sqrt a+\sqrt b}
     \ge (6-i)c(1-\tau).
\]
The only possible deficits are therefore at four and five, of sizes
at most \(2\tau c\) and \(\tau c\), respectively.
At most \(\sum_{v:d(v)\ge4}d(v)\le4X\) patch cells meet a vertex of
degree at least four, since \(d\le4(d-3)\) for \(d\ge4\). Charge
their deficits against \(2cX\), which is the surplus arising from
\(c(6N_R-\sum_{C\in\cT(R)} k(C))\).
Lemma~\ref{lem:euler} and \(P_M(C)\ge u_{k(C)}\) give
\eqref{eq:allnorm-charges}. The coefficient \(2-8\tau\) is
positive, and \(O(R)/N_R\to0\).
\end{proof}

Thus a counterexample to the full conjecture must have, along a
sequence of disk windows, positive density of entirely trivalent
four- or five-edge cells. Accounting for cells at higher-degree
vertices is not the remaining obstruction.

\section{Beyond the regular polygonal norms}
Write \(W_0=V_8\) and let \(H_0\) be the hexagon obtained by
omitting the opposite supporting lines \(x=\pm1\) from \(W_0\),
in the coordinates in which the other sides are
\(y=\pm1\), \(x+y=\pm\sqrt2\), and \(x-y=\pm\sqrt2\).
It has area \(A_6(W_0)\), by \eqref{eq:octprofile}.

\begin{proposition}[A full order interval of exact norms]\label{prop:orderinterval}
For every centrally symmetric convex disk \(W\) with
\(W_0\subset W\subset H_0\), the sharp ordinary mean-perimeter
inequality holds in the full normal convex unit-area class.
These norms include isoperimetrices with any even number of
sides at least eight, outside the affine \(10^{-8}\)
neighborhood of Theorem~\ref{thm:main}, for which the weak
\(1/2\)-Dowker condition still fails.
\end{proposition}
\begin{proof}
Inclusions give \(A_6(W_0)\le A_6(W)\le|H_0|=A_6(W_0)\),
so the sharp benchmark is unchanged. Perimeters are pointwise
monotone in the isoperimetrix by \eqref{eq:mixedper}.
Consequently the exact result for \(W_0\) transfers to \(W\).

For explicit examples let \(t=\sqrt2-1\) and \(\delta=10^{-4}\).
Replacing \(x=\pm1\) by \(x=\pm(1+\delta)\) in the definition
of \(W_0\) gives an octagon in this order interval with area
\(|W_0|+4t\delta-2\delta^2\).
For \(8+2r\) sides with \(r\ge1\), replace the face \(x=1\)
between \(y=-t,t\) by the convex outward polygonal chain on
\[
 x=1+\delta(1-y^2/t^2),\qquad -t\le y\le t,
\]
sampled at the two endpoints and \(r\) distinct interior points,
one of which is at \(y=0\). Replace the opposite face by the
central reflection. The chain is strictly concave in the
\(x\)-coordinate as a function of \(y\); its slope magnitude
is at most \(2\delta/t<1\). Hence it joins the other six sides
convexly and stays inside \(H_0\). It encloses the triangle of
base \(2t\) and height \(\delta\) outside each old face.
All these examples satisfy \(W_0\subset W\subset(1+\delta)W_0\).
The inequality \((1+\delta)(u_5(W_0)+u_7(W_0))<2u_6(W_0)\)
shows that the weak \(1/2\)-Dowker condition still fails.

Finally \(|W|/A_6(W)\) is invariant under nonsingular linear
maps. For the octagonal example and all the chains its ratio
to \(|W_0|/A_6(W_0)\) is at least \(1+\delta/4\). If the affine
sandwich with parameter \(10^{-8}\) of Theorem~\ref{thm:main}
held, this ratio could be at most
\(((1+10^{-8})/(1-10^{-8}))^2<1+\delta/4\).
Thus these examples are genuinely outside that neighborhood.
\end{proof}

\section{Concluding remarks}
The perturbation sizes in the main theorem are sufficient bounds,
not claimed to be sharp. The rigidity conclusion concerns double
periodicity in the exact octagonal norm only. The general
first-moment conjecture for arbitrary centrally symmetric
isoperimetrices and the sharp bound for arbitrary measurable
partitions remain open.

\appendix
\section{Elementary evaluation of the strict inequalities}\label{app:cert}
For clarity, we describe how to check the numerical inequalities
in the text without numerical optimization or computer enumeration.
The constants are finite decimals, interpreted as rational numbers.
The area profiles are explicit sums of tangents; every other
estimate is a scalar inequality in the displayed formulas.
For positive square roots, compare squares. Use
\[
\begin{gathered}
 1.41421356237<\sqrt2<1.41421356238,\qquad
 1.73205080756<\sqrt3<1.73205080758,\\
 3.14159265358979<\pi<3.14159265358980 .
\end{gathered}
\]
The bounds on the square roots follow by squaring; those on
\(\pi\) follow from Machin's identity
\(\pi/4=4\arctan(1/5)-\arctan(1/239)\)
and the alternating arctangent series (ten terms suffice).
For trigonometric functions reduce arguments to \([0,\pi/2]\)
using the usual identities. If \(S_n,C_n\) are the Maclaurin
polynomials of sine and cosine of degree \(n\), then
\[
 S_{15}(x)\le\sin x\le S_{13}(x),\qquad
 C_{14}(x)\le\cos x\le C_{16}(x)
 \quad (0\le x\le\pi/2).
\]
These bounds follow from alternating Taylor series (the terms
decrease from the penultimate degree onward). Evaluate at
the ends of the argument intervals, using monotonicity of sine
and cosine. Divide only by positive intervals and compare
square roots by squaring. For example
\(.36397022<\tan(\pi/9)<.36397025\).
All entries in the gap-allocation and majorization tables
can be verified with these bounds; the optimal allocations
themselves were proved by convexity.

\subsection*{Single-normal allocations and area comparisons}
In \eqref{eq:allocation-table} the last column gives lower bounds
on strictly positive marginal slacks in \eqref{eq:allocation-lambda}.
\begin{equation}\label{eq:allocation-table}
\begin{array}{c|c|c|c|c|c}
 m& k&e & (a,b)&\lambda&\text{positive difference}\\ \hline
10&5& .005,.04,q/2&(2,2)&L_2-L_1&>.0017\\
10&6,7,8,9&.04,q/2&(1,2)&G_2-G_1&>.0032\\
10&10&.04,q/2&(1,1)&L_1-L_0&>.0292\\
14&5,6&.041,.100,q/2&(2,3)&G_3-G_2&>.0053
\end{array}
\end{equation}
For the decagon the following entries bound from below the
area in \eqref{eq:single-allocation} minus \(M_T\).
\begin{equation}\label{eq:dec-normal-table}\vcenter{\hbox{\small \begin{tabular}{@{}cccrr@{}}
\toprule
Tile & \(T\) & \(E\) & Margin at \(E\) & Margin at \(q/2\)\\
\midrule
Source   & \(T_0\) & \(0.005\) & \(0.0001734\) & \(0.13097\)\\
Low \(5\) & \(T_5\) & \(0.04\)  & \(0.01181\)   & \(0.12640\)\\
Low \(6\) & \(T_6\) & \(0.04\)  & \(0.0001974\) & \(0.01356\)\\
Low \(7\) & \(T_7\) & \(0.04\)  & \(0.0015451\) & \(0.01491\)\\
Low \(8\) & \(T_8\) & \(0.04\)  & \(0.0020278\) & \(0.01539\)\\
Low \(9\) & \(T_9\) & \(0.04\)  & \(0.0016455\) & \(0.01501\)\\
Low \(10\)& \(T_{10}\)& \(0.04\)& \(0.0036685\) & \(0.04306\)\\
\bottomrule
\end{tabular}}}\end{equation}
For the tetradecagon the cap is rounded up and the two minimum
areas are rounded down.
\begin{equation}\label{eq:tetra-normal-table}\vcenter{\hbox{\small \begin{tabular}{@{}ccrrr@{}}
\toprule
\(k\)&\(\delta\)&area cap&at \(\delta\)&at \(q/2\)\\
\midrule
5&.041&3.674743&3.674766&3.681102\\
5&.100&3.678099&3.678235&3.681102\\
6&.041&3.524530&3.524543&3.530879\\
6&.100&3.527817&3.528012&3.530879\\
\bottomrule
\end{tabular}}}\end{equation}

For the two-normal estimate in the tetradecagon (the comparison
with \(M=((u_6+8d)/2)^2\)), let \(q_-<q<q_+\) be obtained
by dividing the displayed rational bounds on \(\pi\) by seven.
If \(x_-\le x\le x_+\) and \(0<x_-<x_+<\pi/2\), monotonicity and
the Taylor bounds give the rational enclosure
\[
 \frac{S_{15}(x_-)}{C_{16}(x_-)}
 \le \tan x\le \frac{S_{13}(x_+)}{C_{14}(x_+)} .
\]
Substituting the five arguments, all bounds rounded outwards, gives
\[
\begin{array}{c|cc}
x&\text{lower bound on }\tan x&\text{upper bound}\\ \hline
(q+.141)/2&.3037564165&.3037564166\\
(3q-.041)/2&.7644710368&.7644710369\\
(3q-.100)/2&.7187486287&.7187486288\\
q&.4815746188&.4815746189\\
3q/2&.7974733888&.7974733889
\end{array}
\]
The five-term lower area bound is at least \(3.5475987084\).
The same intervals give
\(A_6=4\tan q+2\tan(3q/2)<3.5212452534\).
Since \(1.8764981358^2>3.5212452534\), we have
\[
 M=(\sqrt{A_6}+.007)^2<(1.8764981358+.007)^2<3.547565228.
\]
These rational comparisons certify a strict
margin greater than \(0.00003348\). No floating-point assumption
is needed.

For the octagonal proof, useful intermediate bounds are
as follows. They are intentionally rounded outwards.
\[
\begin{array}{c|cc}
 &\text{lower}&\text{upper}\\ \hline
 u_5&3.91327337&3.91327338\\
 u_6&3.82458063&3.82458064\\
 u_7&3.73378166&3.73378167\\
 u_8&3.64071888&3.64071889\\
 \gamma&.091930&.091931\\
 m(4)-u_4&.008442&.008443\\
 m(5)-u_5&.003238&.003239\\
 u_7-m(7)&.001131&.001132\\
 2\sqrt{A_5+f(.15)}-u_5&.0097605&.0097606\\
 (h+2c)^2/4-A_6&.0124021&.0124022\\
 \text{right side of \eqref{eq:sender}}&.93635&.93636\\
 \eqref{eq:reverse},\ k=5&.85844&.85845\\
 \eqref{eq:reverse},\ k=6&.84406&.84407\\
 \eqref{eq:reverse},\ k=7&.90770&.90771\\
 2\gamma-8c&.15794&.15795
\end{array}
\]
In the reverse estimates use \(P_M=u_5+3c,h+2c,u_7+.00212\),
respectively. The derivatives of \eqref{eq:manycaps} at
\(L_*\), in the order of its four comparisons, exceed
\(.634,.756,.441,.230\). For the perturbation bound,
\((1-10^{-8})\zeta-13\cdot10^{-8}h>5.02\cdot10^{-7}\).
The incidence proof of Theorem~\ref{thm:sum} groups the
charge counts into the five possible exceptional edge counts;
the displayed inequalities there cover every receiving state
analytically.

In particular, no enumeration of supporting-normal subsets,
rounded step lists, or charge-count configurations is required
by any argument in the paper.

\section{Conditional marking criteria}\label{app:conditional}
This section records two sufficient conditions, including a
perturbed tetradecagonal result, that do not require the full
matching argument.

\begin{theorem}\label{thm:ten-fourteen-routes}
Suppose \((1-10^{-6})V_m\subset W\subset(1+10^{-6})V_m\)
for \(m=10\) or \(14\).
\begin{enumerate}
\item For either \(m\), the sharp first-moment inequality holds
if no entirely trivalent five-edge cell has five genuine sides.
In particular it holds if all cells are centrally symmetric.
\item For \(m=14\) the sharp inequality also holds under the
following weaker condition: every entirely trivalent cell with
five graph edges and five genuine sides has a graph edge of
Euclidean length at least \(19/25\) whose opposite cell has
a graph-edge count different from five and six.
\end{enumerate}
It is enough that the respective condition hold with \(o(N_R)\)
exceptions in the disk windows.
\end{theorem}

\begin{proof}
For part (i), Lemma~\ref{lem:baseline} bounds all deficits by
\(\Delta\); every deficit pentagon meets a vertex of degree at
least four. Centrally symmetric cells cannot be genuine pentagons,
so they satisfy the condition even when some sides are subdivided.
Apply \eqref{eq:common-account} with \(d=\Delta\).
For part (ii), mark an eligible edge of each entirely trivalent
deficit pentagon and charge \(\Delta\) to its opposite tile.
Such a tile receives at most one mark per graph edge. At counts
three, four and at least eight its reserve covers all marks by
Lemma~\ref{lem:baseline}; the long-edge part of that lemma covers
the seven-edge recipients. The marking hypothesis excludes counts
five and six. Now apply \eqref{eq:common-account}.
An exceptional cell costs at most \(\Delta\), so \(o(N_R)\)
exceptions do not affect either conclusion.
\end{proof}

\begin{corollary}
For \(W=V_{14}\), suppose each entirely trivalent deficit
pentagon can assign its mark from Proposition~\ref{prop:tetra-single}
to a distinct paying tile, except for \(o(N_R)\) unassigned marks
in the disk windows. Then the sharp first-moment inequality holds.
\end{corollary}
\begin{proof}
A distinct payer has reserve at least \(d=7/4000\), so it covers the
mark. Use \eqref{eq:common-account}, with a sublinear additional
error for unassigned marks.
\end{proof}

\end{document}